\documentclass[a4paper, 11pt, english]{article}
\usepackage[utf8]{inputenc}
\usepackage[T1]{fontenc}
\usepackage{xcolor}
\usepackage[a4paper]{geometry}
\usepackage{amsmath,amsfonts,amssymb,amsthm}
\usepackage[colorlinks=true,citecolor=red,linkcolor=blue,pdfpagetransition=Blinds,backref=page]{hyperref}
\usepackage{aliascnt}
\usepackage{cleveref}
\numberwithin{equation}{section}
\usepackage{fullpage}
\theoremstyle{plain}
\newtheorem{proposition}{Proposition}[section]
\newaliascnt{theo}{proposition}
\newtheorem{theo}[theo]{Theorem}
\aliascntresetthe{theo}
\newaliascnt{lemma}{proposition}
\newtheorem{lemma}[lemma]{Lemma}
\aliascntresetthe{lemma}
\newaliascnt{cor}{proposition}

\aliascntresetthe{cor}
\newaliascnt{rmk}{proposition}
\newtheorem{rmk}[rmk]{Remark}
\aliascntresetthe{rmk}
\theoremstyle{definition}
\newaliascnt{ass}{proposition}
\newtheorem{ass}[ass]{Assumption}
\aliascntresetthe{ass}
\newaliascnt{defi}{proposition}
\newtheorem{defi}[defi]{Definition}
\aliascntresetthe{defi}
\crefname{theo}{Theorem}{Theorems}
\Crefname{theo}{Theorem}{Theorems}
\crefname{cor}{Corollary}{Corollaries}
\Crefname{cor}{Corollary}{Corollaries}
\crefname{lemma}{Lemma}{Lemmas}
\Crefname{lemma}{Lemma}{Lemmas}
\crefname{proposition}{Proposition}{Propositions}
\Crefname{proposition}{Proposition}{Propositions}
\crefname{ass}{Assumption}{Assumptions}
\Crefname{ass}{Assumption}{Assumptions}
\crefname{defi}{Definition}{Definitions}
\Crefname{defi}{Definition}{Definitions}
\crefname{rmk}{Remark}{Remarks}
\Crefname{rmk}{Remark}{Remarks}
\Crefname{paragraph}{Section}{Sections}
\newcommand{\T}{\mathbb T}
\newcommand{\Z}{\mathbb Z}
\newcommand{\R}{\mathbb R}

\newcommand{\E}{\mathbb E}
\newcommand{\F}{\mathcal F}
\newcommand{\fil}{\mathbb F}
\newcommand{\ind}{\mathbf 1_{\mathcal O}}
\newcommand{\dt}{\,dt}

\newcommand{\keywords}[1]{\noindent\textit{Keywords:} #1}

\title{Controllability of the stochastic heat equation with spatially dependent or nonlinear noise}
\author{V\'ictor Hern\'andez-Santamar\'ia\thanks{V. Hern\'andez-Santamar\'ia was supported by Project CBF2023-2024-116 of SECIHTI and by UNAM-DGAPA-PAPIIT grants IA103826, IN117525, and IN102925 (Mexico).} \and Liliana Peralta\thanks{L. Peralta received support from UNAM-DGAPA-PAPIIT grant IA103826.}}
\date{\today}

\begin{document}
\maketitle

\begin{abstract}
We study the null controllability of the stochastic heat equation on the flat torus driven by a cylindrical multiplicative noise. We consider a class of spatially dependent or nonlinear noise coefficients that may couple different Fourier modes of the solution. Under quantitative assumptions on these interactions, we establish null controllability in any positive time by means of a single control acting in the drift and supported in a measurable set of positive measure. The proof relies on a quantitative rapid stabilization argument combined with a time iteration procedure. The admissible coefficients include spatial multipliers, nonlinear functions of individual Fourier coordinates, and nonlinear functions applied pointwise to finite Fourier projections of the solution.
\end{abstract}



\footnotesize
\begingroup
\hypersetup{linkcolor=blue}
\tableofcontents
\endgroup
\normalsize

\section{Introduction and main results}\label{sec:intro}

\subsection{Setting and motivation}

Let $d\geq1$, $\T^d=(\R/\Z)^d$, and let $\mathcal O\subset\T^d$ be a measurable subset with $|\mathcal O|>0$. Given $T>0$, we consider the stochastic heat equation
\begin{equation}\label{eq:system}
\begin{cases}
    dy-\Delta y\dt=\ind h\dt+
    {\displaystyle\sum_{k\in\Z^d}g_k(y)\,d\beta_k(t)},&0<t<T,\\
    y(0)=y_0.
\end{cases}
\end{equation}
Here $h$ is an external force acting on $\mathcal O$ through the drift, and the maps $g_k:L^2(\T^d)\to L^2(\T^d)$ describe the diffusion coefficient. The processes $(\beta_k)_{k\in\Z^d}$ are independent standard Brownian motions with respect to $\fil$ on a complete filtered probability space $(\Omega,\F,\fil,\mathbb P)$, where $\fil=(\F_t)_{t\geq0}$ satisfies the usual conditions.

To illustrate the noises considered in \eqref{eq:system}, let us take
\begin{equation}\label{eq:intro-noise-models}
    g_k(y)=\mu_k\sin(y_k)e_k
    \qquad\text{and}\qquad
    g_k(y)=\mu_ke_ky.
\end{equation}
Here $(e_k)_{k\in\Z^d}$ is the real Fourier basis defined in \eqref{eq:fourierbasis} below, $y_k=(y,e_k)_{L^2(\T^d)}$, and $(\mu_k)_k$ is a real sequence. In the first case, each Brownian motion acts on one Fourier mode, with an amplitude that depends nonlinearly on that coordinate. In the second, a spatial function multiplies the whole state and can couple different Fourier modes. The assumptions on $(\mu_k)_k$ are different in the two cases and will be specified later.

Given an initial state $y_0$, we ask whether the force $h$ can be chosen so that the solution of \eqref{eq:system} satisfies
\begin{equation*}
    y(T)=0\quad\text{in }L^2(\T^d),\qquad\mathbb P\text{-a.s.}
\end{equation*}
This property is called null controllability, and the force $h$ is then called a control.

The study of controllability for stochastic parabolic equations has attracted considerable attention since the seminal work of \cite{BarbuRascanuTessitore2003}. An important advance was the null controllability result of \cite{TangZhang2010}, obtained by allowing an additional control in the diffusion. In a simplified form, the equation reads
\begin{equation}\label{eq:intro-two-controls}
    dy-\Delta y\,dt=\ind h\,dt+(by+H)\,d\beta(t),
\end{equation}
where $\beta$ is a scalar Brownian motion, $b$ may depend on space, and the second control $H$ directly modifies the stochastic fluctuations throughout the domain (see \cite{LuWangLifting2026} for recent developments in this setting).

The problem becomes more delicate when the control acts only in the drift and the diffusion remains uncontrolled. In this setting, \cite{Lu2011} established null controllability for spatially independent multiplicative coefficients. This result left open whether the assumption of spatial independence could be removed. Such an extension to general bounded adapted coefficients was conjectured in \cite[Section~12.2]{LuZhang2022}.

Very recently, the problem with a single control on the drift has received renewed attention. The diagonal setting of \cite{HSLBP2026} allows infinitely many Brownian motions, with each noise coefficient acting linearly on a single eigenmode of the Laplacian. A different possibility is provided by \cite{LuWang2026}, which treats analytic spatial multipliers on the torus driven by one Brownian motion (see \cite{LiuWu2026} for an extension to measurable space--time control sets). In this case, multiplication by a spatial function can couple different frequencies of the solution.

The general conjecture of \cite{LuZhang2022} was nevertheless disproved by \cite{HuangLiu2026}. In that work, the authors construct a smooth spatial multiplier and a fixed nonzero initial datum that cannot be driven to zero at any positive time by a control acting only in the drift. We therefore ask

\begin{center}
\begin{minipage}{0.9\textwidth}
\centering\itshape
For which noise coefficients can a single localized force drive the solution to zero?
\end{minipage}
\end{center}

Our aim is to contribute to answering this question by considering cylindrical noises whose coefficients may be spatially dependent or nonlinear, while using a single localized control in the drift. Under suitable quantitative assumptions on the diffusion, we prove null controllability of \eqref{eq:system} in any positive time. These assumptions cover both examples in \eqref{eq:intro-noise-models} as well as nonlinear coefficients depending on several Fourier coordinates. In the spatially multiplicative case, interactions between Fourier coordinates can be combined with infinitely many independent Brownian motions. These examples also show that spatial independence is not indispensable for a control construction based on spectral estimates, even though it is assumed in many of the classical results (as recalled for instance in the Introduction of \cite{LuWangLifting2026}).

\subsection{Main results}\label{subsec:main-results}

Before stating our main result, let us specify the assumptions on the diffusion and recall some notation. We assume that there exists $L>0$ such that
\begin{equation}\label{eq:lip}
    \sum_{k\in\Z^d}\|g_k(y)-g_k(z)\|_{L^2(\T^d)}^2
    \leq L^2\|y-z\|_{L^2(\T^d)}^2,
    \qquad y,z\in L^2(\T^d),
\end{equation}
and
\begin{equation}\label{eq:zero}
    g_k(0)=0,\qquad k\in\Z^d.
\end{equation}

For each nonzero vector $k\in\Z^d$, consider the pair $\{k,-k\}$. We choose one vector from each pair by setting
\begin{equation*}
    \Z^d_+
    :=\bigcup_{j=1}^d
      \{k\in\Z^d:k_j>0,\ k_i=0\text{ for every }i>j\},
    \qquad \Z^d_-:=-\Z^d_+.
\end{equation*}
Thus $k\in\Z^d_+$ if and only if its last nonzero coordinate is positive. For $d=1$, note that $\Z_+=\{1,2,\ldots\}$. For $d=2$, $\Z^2_+$ consists of the upper half-plane $\{k_2>0\}$ together with the positive horizontal half-axis $\{k_1>0,\ k_2=0\}$.

We work with the real orthonormal basis $(e_k)_{k\in\Z^d}$ of $L^2(\T^d)$ defined by
\begin{equation}\label{eq:fourierbasis}
    e_k(x)=\begin{cases}
        1,&k=0,\\
        \sqrt{2}\sin(2\pi k\cdot x),&k\in\Z^d_+,\\
        \sqrt{2}\cos(2\pi k\cdot x),&k\in\Z^d_-.
    \end{cases}
\end{equation}
Note that each $e_k$ is an eigenfunction of $-\Delta$. We set
\begin{equation}\label{eq:fourier-data}
    y_k=(y,e_k)_{L^2(\T^d)},\qquad \tau_k=4\pi^2|k|^2,
    \qquad -\Delta e_k=\tau_ke_k,
\end{equation}
where $|\cdot|$ denotes the Euclidean norm on $\R^d$. For $R\geq1$, let us consider the finite-dimensional subspace of $L^2(\T^d)$ given by  $E_R=\operatorname{span}\{e_k:|k|\leq R\}$. We define the orthogonal projections
\begin{equation}\label{eq:projections}
    P_Ry=\sum_{|k|\leq R}y_ke_k,\qquad
    Q_Ry=(I-P_R)y=\sum_{|k|>R}y_ke_k.
\end{equation}

We recall the following classical spectral inequality for finite sums of eigenfunctions: there exist constants $C_0\geq1$ and $C_1>0$, depending only on $d$ and $\mathcal O$, such that
\begin{equation}\label{eq:spectral}
    \|v\|_{L^2(\T^d)}^2\leq C_0e^{C_1R}\|v\|_{L^2(\mathcal O)}^2,
    \qquad v\in E_R,\quad R\geq1.
\end{equation}
For open sets $\mathcal O$, this is the classical Lebeau--Robbiano spectral inequality \cite{LebeauRobbiano1995}. For measurable sets of positive measure, it follows from the periodic Logvinenko--Sereda inequality in \cite{EgidiVeselic2020}.

To formulate the condition on the diffusion, we introduce weighted Fourier energies. The weights and spectral scales will be chosen according to the interactions between modes produced by the coefficients $g_k$.

Fix $a>2C_1$, where $C_1$ is the constant in \eqref{eq:spectral}. Let $(R_j)_{j\geq0}\subset[1,\infty)$ be a sequence of spectral scales. For each $j\geq0$, we consider a weight $w_j:[0,\infty)\to[1,e^{aR_j}]$ satisfying
\begin{equation}\label{eq:weights}
\begin{gathered}
    w_j(r)=e^{aR_j}\quad(0\leq r\leq R_j),
    \qquad w_j(r)=1\quad(r\geq2R_j),\\
    1\leq w_j(r_2)\leq w_j(r_1)\leq e^{aR_j}
    \quad\text{for }R_j\leq r_1\leq r_2\leq2R_j.
\end{gathered}
\end{equation}
Thus the weight is nonincreasing on $(R_j,2R_j)$, where it may have constant intervals and jumps. The low modes $|k|\leq R_j$ receive the large weight $e^{aR_j}$ and will be damped by the control. The high modes $|k|\geq2R_j$ receive weight one and are damped by heat dissipation. The choice of the weight on $(R_j,2R_j)$ remains free and will be adapted to the noise.

We write $w_j(k)=w_j(|k|)$ for $k\in\Z^d$ and set
\begin{equation}\label{eq:lyap}
    V_j(y)=\sum_{k\in\Z^d}w_j(k)|y_k|^2,
    \qquad y\in L^2(\T^d).
\end{equation}
\begin{ass}\label{ass:spectral}
There exist a sequence $(R_j)_{j\geq0}\subset[1,\infty)$, weights $w_j$ satisfying \eqref{eq:weights} and constants $\kappa_j\geq0$ such that
\begin{equation}\label{eq:scales}
    R_{j+1}\geq2R_j\quad(j\geq0),
    \qquad \sup_{j\geq0}\frac{R_{j+1}}{R_j}<\infty,
\end{equation}
and, for every $j\geq0$,
\begin{equation}\label{eq:weightedlip}
    \sum_{k\in\Z^d}V_j\big(g_k(y)\big)
    \leq\kappa_j V_j(y),
    \qquad y\in L^2(\T^d),
\end{equation}
with
\begin{equation}\label{eq:smallness}
    \lim_{j\to\infty}\frac{\kappa_j}{R_j^2}=0.
\end{equation}
\end{ass}

We can now state our main result.
\begin{theo}[Null controllability]\label{thm:main}
Suppose that \eqref{eq:lip}--\eqref{eq:zero} and \Cref{ass:spectral} hold. Then, for any $T>0$ and any $\F_0$-measurable $y_0\in L^2(\Omega;L^2(\T^d))$, there exists a progressively measurable control $h\in L^2(\Omega;L^2(0,T;L^2(\mathcal O)))$ such that the corresponding solution of \eqref{eq:system} satisfies $y(T)=0$, $\mathbb P$-a.s. Moreover, there exists a constant $C>0$, independent of $T$ and $y_0$, such that
\begin{equation}\label{eq:costmain}
    \E\int_0^T\|h(t)\|_{L^2(\mathcal O)}^2\,dt
    \leq Ce^{C/T}\E\|y_0\|_{L^2(\T^d)}^2.
\end{equation}
\end{theo}

Let us return to the two examples in \eqref{eq:intro-noise-models} and make their assumptions precise.
\begin{itemize}
    \item \textit{Nonlinear diagonal noise.}
    Let $g_k(y)=f_k(y_k)e_k$, where $f_k:\R\to\R$ satisfies $f_k(0)=0$ and, for some $L_0>0$ independent of $k$,
    \begin{equation*}
        |f_k(r)-f_k(s)|\leq L_0|r-s|,
        \qquad r,s\in\R,\quad k\in\Z^d.
    \end{equation*}
    Then \eqref{eq:weightedlip} holds with $\kappa_j=L_0^2$ for every family of weights satisfying \eqref{eq:weights}. For the first example in \eqref{eq:intro-noise-models}, it suffices that $(\mu_k)_k$ be bounded, and one may take $\kappa_j=\sup_k|\mu_k|^2$.

    \item \textit{Spatially dependent multiplicative noise.}
    Let $g_k(y)=\mu_ke_ky$ and assume $\sum_k\mu_k^2e^{a|k|}<\infty$ for some $a>2C_1$. Each coefficient multiplies the whole state and therefore couples different Fourier modes.

    For this example, we choose the weights
\begin{equation}\label{eq:linearweights}
    w_j(r)=\begin{cases}
       e^{aR_j},&0\leq r\leq R_j,\\
       e^{a(2R_j-r)},&R_j<r<2R_j,\\
       1,&r\geq2R_j.
    \end{cases}
\end{equation}
For these weights, $\log w_j$ is Lipschitz with constant $a$, which controls the loss caused by shifts of Fourier frequencies. Assumption~\ref{ass:spectral} involves the control region $\mathcal O$ through the restriction $a>2C_1$. A smaller control region may require a larger $a$.

    With the weights \eqref{eq:linearweights}, \eqref{eq:weightedlip} holds with $\kappa_j=2\sum_k\mu_k^2e^{a|k|}$, independently of the spectral scale. An explicit admissible choice is $\mu_k=e^{-\eta|k|^2/2}$ for any $\eta>0$. This example gives null controllability with analytic spatial coefficients and infinitely many independent Brownian motions, complementing the result of \cite{LuWang2026} for an equation driven by one Brownian motion.\footnote{Here the Fourier decay is constrained by $a>2C_1$, with $C_1$ from \eqref{eq:spectral}. For general spatial multipliers, our condition is slightly more restrictive than the arbitrary uniform positive width of analyticity allowed in \cite{LuWang2026}. See Remark~\ref{rem:noise-analytic-multipliers}.}

\end{itemize}

We would like to emphasize that our result also covers other interesting situations. For instance,
\begin{itemize}
    \item \textit{Pointwise nonlinearities on finitely many modes.}
    Fix $N\geq1$ and consider the coefficients
    \begin{equation*}
        g_k(y)=f_k(P_Ny),
    \end{equation*}
    where the scalar functions $f_k:\R\to\R$ vanish at zero. We assume that the resulting coefficients satisfy \eqref{eq:lip} with $L=L_0$. These coefficients may couple several Fourier coordinates and generate arbitrarily high frequencies. Taking $R_0\geq N$, \eqref{eq:weightedlip} holds with $\kappa_j=L_0^2$ for every family of weights satisfying \eqref{eq:weights}.
\end{itemize}

Section~\ref{sec:noise-examples} discusses these and other examples in more detail.

\subsection{Main ideas of the proof}\label{sec:main-ideas}

Our aim is to extend the stabilization and time iteration approach of \cite{HSLBP2026}, based on the deterministic stabilization method of \cite{Xiang2024}, to noise coefficients that may be nonlinear and couple different Fourier modes.

The proof has two main ingredients:
\begin{itemize}
    \item a quantitative rapid stabilization estimate obtained with a localized control,
    \item a time iteration that concatenates the stabilizing controls to reach $y(T)=0$.
\end{itemize}

We discuss the stabilization step in more detail to explain the choice of weights and the conditions on the noise. At each scale $R_j$, we seek mean-square decay at a rate proportional to $R_j^2$. A localized force damps the low modes, while heat dissipation damps the high modes. The difficulty is that the noise may transfer energy between these two groups of modes.

Let us first recall the diagonal case. If $g_k(y)=\mu_k y_ke_k$, with $(\mu_k)_k$ bounded, then
\begin{equation}\label{eq:intro-diagonal-projections}
    P_{R_j}g_k(y)=g_k(P_{R_j}y),\qquad
    Q_{R_j}g_k(y)=g_k(Q_{R_j}y).
\end{equation}
Thus the noise does not mix low and high frequencies. Following \cite{HSLBP2026}, we use the energy
\begin{equation}\label{eq:intro-sharp-energy}
    V_j^\sharp(y)=e^{aR_j}\|P_{R_j}y\|_{L^2}^2+\|Q_{R_j}y\|_{L^2}^2
\end{equation}
to study the long time behavior of the controlled solution. Indeed, since $\|y\|_{L^2}^2\leq V_j^\sharp(y)\leq e^{aR_j}\|y\|_{L^2}^2$, decay of its expectation gives mean-square decay of the solution. To obtain this decay, we may take
\begin{equation}\label{eq:intro-diagonal-feedback}
    h(t)=-C_0R_j^2e^{C_1R_j}
    \left.P_{R_j}y(t)\right|_{\mathcal O}.
\end{equation}
By the spectral inequality \eqref{eq:spectral}, this choice damps the low modes at a rate proportional to $R_j^2$. But since the control acts only on $\mathcal O$, the force $\ind h$ may also contain high frequencies. Their weight in $V_j^\sharp$ is one, and their contribution is estimated through the control norm
\begin{equation*}
    \|h(t)\|_{L^2(\mathcal O)}^2
    \leq C_0^2R_j^4e^{2C_1R_j}
    \|P_{R_j}y(t)\|_{L^2}^2.
\end{equation*}
The choice $a>2C_1$ ensures that $C_0^2e^{2C_1R_j}\leq e^{aR_j}$ for large $R_j$, so the damping of the weighted low modes absorbs this contribution. Taking $R_j$ sufficiently large in terms of the noise amplitudes and $\mathcal O$, the controlled solution satisfies
\begin{equation}\label{eq:intro-diagonal-decay}
    \E\|y(t)\|_{L^2}^2
    \leq e^{aR_j}e^{-R_j^2(t-s)/2}\E\|y(s)\|_{L^2}^2,
    \qquad t\geq s.
\end{equation}

Let us now see why this energy does not give the required estimate for the spatial multiplier $g(y)=\cos(2\pi x)y$ in dimension one. Set $N=\lfloor R_j\rfloor$ and take $v=e_{-(N+1)}=\sqrt2\cos(2\pi(N+1)x)$. Then
\begin{equation}\label{eq:intro-cosine-modes}
    g(v)=\frac12e_{-N}+\frac12e_{-(N+2)}.
\end{equation}
The input frequency $N+1>R_j$ receives weight one, while the output frequency $N\leq R_j$ receives weight $e^{aR_j}$. Hence
\begin{equation}\label{eq:intro-cosine-loss}
    \frac{V_j^\sharp(g(v))}{V_j^\sharp(v)}=\frac{e^{aR_j}+1}{4}.
\end{equation}
A transfer between neighboring frequencies thus produces an exponential loss: \eqref{eq:weightedlip} with this energy would require $\kappa_j\geq(e^{aR_j}+1)/4$, contradicting \eqref{eq:smallness}.

This example suggests replacing the jump of the weight at $R_j$ by a gradual decrease. For the profile \eqref{eq:linearweights}, $\log w_j$ is Lipschitz with constant $a$, and hence $w_j(r\pm1)\leq e^aw_j(r)$ for $r\geq1$, independently of $j$. Since multiplication by $\cos(2\pi x)$ shifts Fourier frequencies by $\pm1$, we obtain
\begin{equation}\label{eq:intro-cosine-weighted}
    V_j\big(\cos(2\pi x)y\big)\leq e^aV_j(y),
\end{equation}
and \eqref{eq:weightedlip} holds with $\kappa_j=e^a$, independently of $j$.

More generally, the weights must be chosen according to the noise. To estimate $\kappa_j$, we compare the weight of each input mode with the weights of the modes it generates through the coefficients $g_k$. For diagonal noise, input and output receive the same weight, so any weights satisfying \eqref{eq:weights} are admissible. Other interactions may require different profiles.

The price to pay is that the localized control used above must also be modified. In $V_j^\sharp$, all frequencies above $R_j$ receive weight one. With the new weights, the force associated with \eqref{eq:intro-diagonal-feedback} may contain frequencies in $(R_j,2R_j]$, where the weight may be exponentially large. We therefore use the spectral inequality \eqref{eq:spectral} to construct a localized control $h_j$ satisfying
\begin{equation}\label{eq:intro-feedbackprojection}
    P_{2R_j}(\ind h_j(y))=-R_j^2P_{R_j}y.
\end{equation}
Thus the force damps the low modes and has no component at intermediate frequencies. Its remaining part lies above $2R_j$, where the weight is one and heat dissipation absorbs its contribution.

The construction of $h_j$ depends only on $\mathcal O$ and $R_j$. For large $R_j$, the control and heat dissipation contribute at most $-R_j^2V_j(y)$ to the energy balance, for every weight satisfying \eqref{eq:weights}. We can therefore adapt the weights to the noise, as illustrated in Section~\ref{sec:noise-examples}.

The same energy argument applies to the nonlinear coefficients in \Cref{ass:spectral}. After taking expectations in It\^o's formula, the contribution of the noise is controlled by
\begin{equation}\label{eq:intro-noise-bound}
    \sum_k V_j(g_k(y))\leq\kappa_jV_j(y),
\end{equation}
as required by \eqref{eq:weightedlip}. The condition $\kappa_j=o(R_j^2)$ allows this contribution to be absorbed by the damping and gives \eqref{eq:intro-diagonal-decay} for the general coefficients. This weighted stabilization estimate is established in Section~\ref{sec:feedback}.

Once this estimate is available, we adapt the time iteration of \cite{HSLBP2026} to the sequence $(R_j)_j$ in \Cref{ass:spectral}. We concatenate the controls on successively shorter intervals, so that the accumulated decay drives the state to zero in finite time and yields an admissible control. The details are given in Section~\ref{sec:control}.

\subsection{Outline}

The rest of the paper is organized as follows. Section~\ref{sec:prelim} contains preliminary results regarding well-posedness. Section~\ref{sec:feedback} develops a quantitative stabilization argument, which is then used in Section~\ref{sec:control} to prove null controllability of our system. Section~\ref{sec:noise-examples} presents and discusses different examples of admissible noises. Finally, Section~\ref{sec:limitations} discusses the scope and limitations of our spectral assumption for more general pointwise nonlinearities.

\section{Some preliminary results and tools}\label{sec:prelim}\label{sec:stochastic}

We recall the well-posedness result and the $L^2$ It\^o formula for the stochastic heat equation. We also relate the series representation of the noise to its formulation in terms of a cylindrical Brownian motion.

Let $T>0$. We consider the stochastic heat equation with a source $f$ and an additional drift $F(y)$ given by
\begin{equation}\label{eq:general-forward}
\begin{cases}
    dy-\Delta y\,dt=(F(y)+f)\,dt
       +\displaystyle\sum_{k\in\Z^d}g_k(y)\,d\beta_k(t),&0<t<T,\\
    y(0)=y_0.
\end{cases}
\end{equation}
The drift $F$ will be used in Section~\ref{sec:feedback} to describe the closed-loop system. We assume that $F:L^2(\T^d)\to L^2(\T^d)$ satisfies, for some $L_F\geq0$,
\begin{equation}\label{eq:F-assumptions}
    F(0)=0,\qquad
    \|F(v)-F(z)\|_{L^2}\leq L_F\|v-z\|_{L^2},
    \qquad v,z\in L^2(\T^d),
\end{equation}
and that the diffusion coefficients satisfy \eqref{eq:lip}--\eqref{eq:zero}.

\begin{defi}\label{def:weak}
Let $y_0\in L^2(\Omega;L^2(\T^d))$ be $\F_0$-measurable and let $f\in L^2(\Omega;L^2(0,T;L^2(\T^d)))$ be progressively measurable. A progressively measurable process $y$ is called a weak solution of \eqref{eq:general-forward} if
\begin{equation*}
    y\in L^2(\Omega;C([0,T];L^2(\T^d)))\cap L^2(\Omega;L^2(0,T;H^1(\T^d)))
\end{equation*}
and, for every $\varphi\in H^1(\T^d)$, it satisfies
\begin{align}\label{eq:weak-general-heat}
    (y(t),\varphi)_{L^2(\T^d)}
    &=(y_0,\varphi)_{L^2(\T^d)}-\int_0^t(\nabla y(r),\nabla\varphi)_{L^2(\T^d)}\,dr\notag\\
    &\quad+\int_0^t(F(y(r))+f(r),\varphi)_{L^2(\T^d)}\,dr\notag\\
    &\quad+\sum_{k\in\Z^d}\int_0^t(g_k(y(r)),\varphi)_{L^2(\T^d)}\,d\beta_k(r),
\end{align}
$\mathbb P$-a.s. for all $t\in[0,T]$.
\end{defi}

The series of stochastic integrals converges in $L^2(\Omega)$ for each $t\in[0,T]$, by \eqref{eq:lip}--\eqref{eq:zero} (see Remark~\ref{rem:noise-operator} for further details).

Under \eqref{eq:lip}--\eqref{eq:zero} and \eqref{eq:F-assumptions}, we have the following well-posedness result.

\begin{proposition}\label{prop:wp}
For every $T>0$, every $\F_0$-measurable $y_0\in L^2(\Omega;L^2(\T^d))$ and every progressively measurable $f\in L^2(\Omega;L^2(0,T;L^2(\T^d)))$, system \eqref{eq:general-forward} has a weak solution in the sense of Definition~\ref{def:weak}, which is unique up to indistinguishability. Moreover, there exists a constant $C>0$, depending only on $T$, $L$ and $L_F$, such that
\begin{align}\label{eq:wp}
    &\E\sup_{0\leq t\leq T}\|y(t)\|_{L^2}^2
       +\E\int_0^T\|\nabla y(t)\|_{L^2}^2\,dt\leq C\left(\E\|y_0\|_{L^2}^2
       +\E\int_0^T\|f(t)\|_{L^2}^2\,dt\right).
\end{align}
\end{proposition}

Existence and uniqueness follow from \cite[Theorem~4.2.4]{LiuRockner2015}. Estimate \eqref{eq:wp} is obtained by applying It\^o's formula to $\|y\|_{L^2}^2$, followed by the Burkholder--Davis--Gundy inequality \cite[Proposition~D.0.1(i)]{LiuRockner2015} and Gronwall's lemma. Note that the controlled equation \eqref{eq:system} corresponds to $F=0$ and $f=\ind h$.

\begin{rmk}\label{rem:initial-time}
Let $s\in[0,T)$ be a given time. Proposition~\ref{prop:wp} also holds for the equation on $[s,T]$ with an $\mathcal{F}_s$-measurable initial datum $y_s\in L^2(\Omega;L^2(\mathbb{T}^d))$ and a progressively measurable source $f\in L^2(\Omega;L^2(s,T;L^2(\mathbb{T}^d)))$ (see \cite[Remark 4.2.11]{LiuRockner2015}). In this case, \eqref{eq:weak-general-heat} holds with $y_0$ replaced by $y_s$ and with all integrals taken over $[s,t]$, the supremum and the time integrals in \eqref{eq:wp} are taken over $[s,T]$, and the constant depends only on $T-s$, $L$ and $L_F$.
\end{rmk}

\begin{rmk}[Relation with a cylindrical Brownian motion]\label{rem:noise-operator}
Let $\mathfrak U=\ell^2(\Z^d)$ with canonical basis $(f_k)_k$. For $v\in L^2(\T^d)$, define $g(v):\mathfrak U\to L^2(\T^d)$ by $g(v)u=\sum_k u_kg_k(v)$, where $u=(u_k)_k\in\mathfrak U$. Under \eqref{eq:lip}--\eqref{eq:zero}, this is a Hilbert--Schmidt operator. Writing $\mathcal L_2(\mathfrak U;L^2(\T^d))$ for the space of Hilbert--Schmidt operators, condition \eqref{eq:lip} becomes
\begin{equation*}
    \|g(v)-g(z)\|_{\mathcal L_2(\mathfrak U;L^2(\T^d))}^2
    =\sum_{k\in\Z^d}\|g_k(v)-g_k(z)\|_{L^2}^2
    \leq L^2\|v-z\|_{L^2}^2,
    \qquad v,z\in L^2(\T^d).
\end{equation*}
Let $W$ be the cylindrical Brownian motion on $\mathfrak U$, formally written as $W(t)=\sum_{k\in\Z^d}\beta_k(t)f_k$. Then the stochastic term in \eqref{eq:system} can equivalently be written as
\begin{equation*}
    \sum_{k\in\Z^d}\int_0^t g_k(y(r))\,d\beta_k(r)
    =\int_0^t g(y(r))\,dW(r),
\end{equation*}
see \cite[Section~2.5.2]{LiuRockner2015}.
We use the series representation to keep the coefficients $g_k$ explicit in the assumptions on the diffusion and in the energy estimates.
\end{rmk}

We shall also use the following form of It\^o's formula; see \cite[Theorem~4.2.5]{LiuRockner2015}. Let $[s,b]$ be a deterministic interval and let $u$ be an adapted process such that
\begin{equation*}
    u\in L^2(\Omega;C([s,b];L^2(\T^d)))\cap L^2(\Omega;L^2(s,b;H^1(\T^d))),
\end{equation*}
satisfying
\begin{equation*}
    du-\Delta u\,dt=f\,dt+\sum_{k\in\Z^d}G_k\,d\beta_k(t).
\end{equation*}
in the sense of Definition~\ref{def:weak} on $[s,b]$. We assume that $f\in L^2(\Omega;L^2(s,b;L^2(\T^d)))$ is progressively measurable and that the $L^2(\T^d)$-valued processes $G_k$ are progressively measurable, with
\begin{equation*}
    \E\int_s^b\sum_{k\in\Z^d}\|G_k(r)\|_{L^2}^2\,dr<\infty.
\end{equation*}
Then, $\mathbb P$-a.s. for all $t\in[s,b]$,
\begin{align}\label{eq:ito-heat-energy}
    \|u(t)\|_{L^2}^2+2\int_s^t\|\nabla u(r)\|_{L^2}^2\,dr
    &=\|u(s)\|_{L^2}^2+2\int_s^t(f(r),u(r))_{L^2(\T^d)}\,dr\notag\\
    &\quad+\int_s^t\sum_{k\in\Z^d}\|G_k(r)\|_{L^2}^2\,dr\notag\\
    &\quad+2\sum_{k\in\Z^d}\int_s^t(u(r),G_k(r))_{L^2(\T^d)}\,d\beta_k(r).
\end{align}
Set
\begin{equation*}
    \mathcal M(t):=2\sum_{k\in\Z^d}\int_s^t(u(r),G_k(r))_{L^2(\T^d)}\,d\beta_k(r).
\end{equation*}
Then $\mathcal M$ is a martingale on $[s,b]$ and $\E\mathcal M(t)=0$ for every $t\in[s,b]$. Indeed, by Cauchy--Schwarz,
\begin{align}\label{eq:energy-martingale}
    &\E\left(4\int_s^b\sum_{k\in\Z^d}|(u(r),G_k(r))_{L^2(\T^d)}|^2\,dr\right)^{1/2}\notag\\
    &\qquad\leq2\left(\E\sup_{s\leq t\leq b}\|u(t)\|_{L^2}^2\right)^{1/2}
       \left(\E\int_s^b\sum_{k\in\Z^d}\|G_k(r)\|_{L^2}^2\,dr\right)^{1/2}<\infty,
\end{align}
and the claim follows from \cite[Proposition~D.0.1(ii)]{LiuRockner2015}.

\section{Spectrally localized feedback and weighted energy estimates}\label{sec:feedback}

In this section, we establish a quantitative rapid stabilization result for \eqref{eq:system} at a fixed spectral radius $R\geq1$, with explicit decay and control estimates in terms of $R$.

Let $a>2C_1$, where $C_1$ is the constant in \eqref{eq:spectral}. We take a weight $w$ satisfying \eqref{eq:weights} for some $R$. We denote the corresponding energy by
\begin{equation}\label{eq:fixed-energy}
    V(y)=\sum_{k\in\Z^d}w(k)|y_k|^2,\qquad w(k)=w(|k|).
\end{equation}

For a bounded linear operator $h_R:L^2(\T^d)\to E_{2R}$, we consider the controlled system
\begin{equation}\label{eq:closed}
\begin{cases}
    dy-\Delta y\,dt=\ind h_R(y)\,dt+
       \displaystyle\sum_{k\in\Z^d}g_k(y)\,d\beta_k(t),&s<t<b,\\
    y(s)=y_s,
\end{cases}
\end{equation}
where $0\leq s<b$ and $y_s\in L^2(\Omega;L^2(\T^d))$ is $\F_s$-measurable. Since $y\mapsto\ind h_R(y)$ is bounded and linear, \eqref{eq:closed} is well posed by Proposition~\ref{prop:wp} and Remark~\ref{rem:initial-time}, with $F=\ind h_R$ and $f=0$.

We assume that \eqref{eq:lip}--\eqref{eq:zero} hold and that, for some $\kappa\geq0$,
\begin{equation}\label{eq:fixed-weightedlip}
    \sum_{k\in\Z^d}V\big(g_k(y)\big)
    \leq\kappa V(y),\qquad y\in L^2(\T^d).
\end{equation}

The main result of this section reads as follows.

\begin{proposition}[Rapid stabilization]\label{prop:stab}
There exists $R_*\geq1$, depending only on $a$, $d$ and $\mathcal O$, such that, for every $R\geq R_*$, there exists a bounded linear operator $h_R:L^2(\T^d)\to E_{2R}$, depending only on $R$ and $\mathcal O$, with the following property. For every weight $w$ satisfying \eqref{eq:weights}, if \eqref{eq:fixed-weightedlip} holds with $\kappa\leq R^2/2$, then, for every $0\leq s<b$ and every $\F_s$-measurable $y_s\in L^2(\Omega;L^2(\T^d))$, the solution of \eqref{eq:closed} satisfies
\begin{equation}\label{eq:decay}
    \E V(y(t))\leq e^{-R^2(t-s)/2}\E V(y_s),
\end{equation}
for every $t\in[s,b]$.
In particular,
\begin{equation}\label{eq:decayunweighted}
    \E\|y(t)\|_{L^2}^2\leq e^{aR}e^{-R^2(t-s)/2}\E\|y_s\|_{L^2}^2.
\end{equation}
Moreover,
\begin{equation}\label{eq:coststage}
    \E\int_s^b\|h_R(y(t))\|_{L^2(\mathcal O)}^2\,dt
    \leq2R^2e^{aR}\E\|y_s\|_{L^2}^2.
\end{equation}
\end{proposition}

We postpone the proof of \Cref{prop:stab} to the end of this section. First, we construct the linear operator $h_R$, derive a weighted It\^o identity and estimate its terms.

\begin{rmk}\label{rem:stabilization-barbu}
We would like to mention that Proposition~\ref{prop:stab} is of independent interest. For spatially multiplicative noise, exponential stabilization on bounded domains is established in \cite[Theorem~2.1]{Barbu2013} under a geometric condition on the uncontrolled region that also limits the decay rate. The noises considered in Section~\ref{sec:noise-multipliers} share this multiplicative structure, and our stabilization result applies to them under condition~\eqref{eq:noise-multiplier-condition}. Our contribution is that  Proposition~\ref{prop:stab} also covers other types of noise (including nonlinear coefficients) with any prescribed exponential decay rate.
\end{rmk}

\subsection{Construction of the feedback operator}\label{sec:spectral}

The first step is to construct a linear feedback operator $h_R$. For this, we adapt some ideas from \cite{Xiang2024}, which rely on a spectral inequality of the form \eqref{eq:spectral}. In our case, we modify the construction so that the localized force damps the modes in $E_R$ and has zero projection onto the frequencies $R<|k|\leq2R$. This leaves the weight $w$ on $(R,2R)$ free to be chosen according to the noise.

For $r\geq1$, recall that $P_r:L^2(\T^d)\to E_r$ is the orthogonal projection defined in \eqref{eq:projections}. We introduce the linear operator
\begin{equation}\label{eq:gram}
    \mathcal J_r:E_r\to E_r,\qquad \mathcal J_rv=P_r(\ind v).
\end{equation}
For $v,z\in E_r$, the orthogonality of $P_r$ gives
\begin{align*}
    (\mathcal J_rv,z)_{L^2(\T^d)}
    &=(P_r(\ind v),z)_{L^2(\T^d)}=(\ind v,P_rz)_{L^2(\T^d)}
      =(v,z)_{L^2(\mathcal O)}.
\end{align*}
Hence $\mathcal J_r$ is symmetric. In the basis $(e_k)_{|k|\leq r}$, it is represented by the Gram matrix $\big((e_\ell,e_k)_{L^2(\mathcal O)}\big)_{|k|,|\ell|\leq r}$. Taking $z=v$ and using \eqref{eq:spectral}, we obtain
\begin{equation}\label{eq:grambound}
    (\mathcal J_rv,v)_{L^2(\T^d)}=\|v\|_{L^2(\mathcal O)}^2
    \geq C_0^{-1}e^{-C_1r}\|v\|_{L^2}^2.
\end{equation}
Consequently, $\mathcal J_r$ is positive definite and hence invertible on the finite-dimensional space $E_r$. To estimate its inverse, we apply \eqref{eq:grambound} to $\mathcal J_r^{-1}v$ and use the Cauchy--Schwarz inequality to get
\begin{equation*}
    C_0^{-1}e^{-C_1r}\|\mathcal J_r^{-1}v\|_{L^2}^2
    \leq(v,\mathcal J_r^{-1}v)_{L^2(\T^d)}
    \leq\|v\|_{L^2}\|\mathcal J_r^{-1}v\|_{L^2}.
\end{equation*}
It follows that
\begin{equation}\label{eq:graminverse}
    \|\mathcal J_r^{-1}v\|_{L^2}\leq C_0e^{C_1r}\|v\|_{L^2},\qquad \forall v\in E_r.
\end{equation}

Since $E_R\subset E_{2R}$, we have $P_Ry\in E_{2R}$ for every $y\in L^2(\T^d)$, and we define
\begin{equation}\label{eq:feedback}
    h_R(y)=-R^2\mathcal J_{2R}^{-1}P_Ry.
\end{equation}
By \eqref{eq:graminverse}, this defines a bounded linear operator from $L^2(\T^d)$ to $E_{2R}$, which depends only on $R$ and $\mathcal O$. We use the restriction of $h_R(y)$ to $\mathcal O$ as the control.

Since $h_R(y)\in E_{2R}$, definition \eqref{eq:gram} gives
\begin{align}\label{eq:feedbackprojection}
    P_{2R}(\ind h_R(y))
    &=\mathcal J_{2R}h_R(y)=-R^2\mathcal J_{2R}\mathcal J_{2R}^{-1}P_Ry
      =-R^2P_Ry.
\end{align}
Thus, up to frequency $2R$, the force damps the modes in $E_R$ and vanishes on $R<|k|\leq2R$. The force $\ind h_R(y)$ may still contain frequencies above $2R$, whose contribution to the energy is estimated below.

Since $I=P_{2R}+Q_{2R}$, identity \eqref{eq:feedbackprojection} yields the decomposition
\begin{equation}\label{eq:force-decomposition}
    \ind h_R(y)=-R^2P_Ry+Q_{2R}(\ind h_R(y)).
\end{equation}
The cancellation on $R<|k|\leq2R$ holds for the localized force $\ind h_R(y)$, while the function $h_R(y)$ itself may contain these frequencies.

Finally, we estimate the norm of the control on $\mathcal O$. Since $h_R(y)\in E_{2R}$, \eqref{eq:grambound}, \eqref{eq:feedbackprojection} and \eqref{eq:graminverse} give
\begin{align}\label{eq:feedbackcost}
    \|h_R(y)\|_{L^2(\mathcal O)}^2
    &=(\mathcal J_{2R}h_R(y),h_R(y))_{L^2(\T^d)}=R^4(P_Ry,\mathcal J_{2R}^{-1}P_Ry)_{L^2(\T^d)}\notag\\
    &\leq R^4\|P_Ry\|_{L^2}\|\mathcal J_{2R}^{-1}P_Ry\|_{L^2}\notag\\
    &\leq C_0R^4e^{2C_1R}\|P_Ry\|_{L^2}^2.
\end{align}

\subsection{The weighted energy}

We now combine the properties of the feedback $h_R$ with the weighted energy $V$ defined in \eqref{eq:fixed-energy}. Since $1\leq w(k)\leq e^{aR}$,
\begin{equation}\label{eq:equivalence}
    \|y\|_{L^2}^2\leq V(y)\leq e^{aR}\|y\|_{L^2}^2.
\end{equation}

We take $h_R$ as in \eqref{eq:feedback} and let $y$ be the solution of \eqref{eq:closed}, which satisfies
\begin{equation*}
    y\in L^2(\Omega;C([s,b];L^2(\T^d)))
       \cap L^2(\Omega;L^2(s,b;H^1(\T^d))).
\end{equation*}

Since $w(\ell)=1$ for $|\ell|\geq2R$, we can rewrite \eqref{eq:fixed-energy} as
\begin{equation}\label{eq:energy-finite-correction}
    V(y)=\|y\|_{L^2}^2+
       \sum_{|\ell|\leq2R}(w(\ell)-1)|y_\ell|^2.
\end{equation}
We compute its differential by applying It\^o's formula to the two terms separately. First, applying It\^o's formula \eqref{eq:ito-heat-energy} on $[s,t]$ with $u=y$, $f=\ind h_R(y)$ and $G_k=g_k(y)$, we have
\begin{align}\label{eq:ito-unweighted}
    d\|y\|_{L^2}^2
    &=\left[-2\|\nabla y\|_{L^2}^2+2(y,\ind h_R(y))_{L^2(\T^d)}
       +\sum_{k\in\Z^d}\|g_k(y)\|_{L^2}^2\right]dt\notag\\
    &\quad+2\sum_{k\in\Z^d}(y,g_k(y))_{L^2(\T^d)}\,d\beta_k(t).
\end{align}
On the other hand, testing the weak formulation of \eqref{eq:closed} (see \eqref{eq:weak-general-heat} and Remark~\ref{rem:initial-time}) with $\varphi=e_\ell$ shows that each Fourier coefficient $y_\ell$ satisfies the real-valued stochastic differential equation
\begin{equation}\label{eq:fourier-sde}
    dy_\ell(t)+\tau_\ell y_\ell(t)\,dt
    =(\ind h_R(y(t)))_\ell\,dt
       +\sum_{k\in\Z^d}(g_k(y(t)))_\ell\,d\beta_k(t),
\end{equation}
with $y_\ell(s)=(y_s,e_\ell)_{L^2(\T^d)}$. Here $(\ind h_R(y))_\ell=(\ind h_R(y),e_\ell)_{L^2(\T^d)}$ and $(g_k(y))_\ell=(g_k(y),e_\ell)_{L^2(\T^d)}$.

Applying It\^o's formula to the real-valued semimartingale $y_\ell$ in \eqref{eq:fourier-sde}, with the function $x\mapsto x^2$, we obtain
\begin{align}\label{eq:ito-fourier}
    d|y_\ell(t)|^2
    &=\Big[-2\tau_\ell|y_\ell(t)|^2
       +2y_\ell(t)(\ind h_R(y(t)))_\ell+\sum_{k\in\Z^d}|(g_k(y(t)))_\ell|^2\Big]dt\notag\\
    &\quad+2\sum_{k\in\Z^d}y_\ell(t)(g_k(y(t)))_\ell\,d\beta_k(t).
\end{align}
Multiplying \eqref{eq:ito-fourier} by $w(\ell)-1$, summing over $|\ell|\leq2R$ and adding \eqref{eq:ito-unweighted} gives
\begin{align}\label{eq:ito-expanded}
    dV(y)+2D(y)\,dt
    &=2\left[(y,\ind h_R(y))_{L^2(\T^d)}+
       \sum_{|\ell|\leq2R}(w(\ell)-1)y_\ell(\ind h_R(y))_\ell\right]dt\notag\\
    &\quad+\sum_{k\in\Z^d}\left[\|g_k(y)\|_{L^2}^2+
       \sum_{|\ell|\leq2R}(w(\ell)-1)|(g_k(y))_\ell|^2\right]dt\notag\\
    &\quad+2\sum_{k\in\Z^d}\left[(y,g_k(y))_{L^2(\T^d)}+
       \sum_{|\ell|\leq2R}(w(\ell)-1)y_\ell(g_k(y))_\ell\right]d\beta_k(t),
\end{align}
where, for $y\in H^1(\T^d)$, we have denoted
\begin{equation*}
    D(y)=\sum_{k\in\Z^d}\tau_kw(k)|y_k|^2
       =\|\nabla y\|_{L^2}^2+
       \sum_{|\ell|\leq2R}\tau_\ell(w(\ell)-1)|y_\ell|^2,
\end{equation*}
with $\tau_k=4\pi^2|k|^2$, as in \eqref{eq:fourier-data}.

To rewrite the right-hand side of \eqref{eq:ito-expanded}, we introduce the bounded operator $M:L^2(\T^d)\to L^2(\T^d)$ defined by
\begin{equation*}
    My=\sum_{\ell\in\Z^d}w(\ell)y_\ell e_\ell
       =y+\sum_{|\ell|\leq2R}(w(\ell)-1)y_\ell e_\ell.
\end{equation*}
Then $V(y)=(My,y)_{L^2(\T^d)}$ and, for $z\in L^2(\T^d)$,
\begin{equation*}
    (My,z)_{L^2(\T^d)}
    =(y,z)_{L^2(\T^d)}+
       \sum_{|\ell|\leq2R}(w(\ell)-1)y_\ell z_\ell.
\end{equation*}
Taking $z=\ind h_R(y)$ and $z=g_k(y)$ gives the feedback and stochastic integral terms in \eqref{eq:ito-expanded}, respectively. The remaining bracket equals $V(g_k(y))$ by \eqref{eq:energy-finite-correction}. We therefore obtain
\begin{align}\label{eq:ito}
    dV(y(t))
    &=\left[-2D(y(t))+2(My(t),\ind h_R(y(t)))_{L^2(\T^d)}
       +\sum_{k\in\Z^d}V(g_k(y(t)))\right]dt\notag\\
    &\quad+2\sum_{k\in\Z^d}(My(t),g_k(y(t)))_{L^2(\T^d)}\,d\beta_k(t).
\end{align}

We use the following auxiliary lemma to estimate the terms involving $D$ and $h_R$ in \eqref{eq:ito}.

\begin{lemma}\label{lem:det}
There exists $R_*\geq1$, depending only on $a$, $d$ and $\mathcal O$, with the following property. Let $R\geq R_*$, and let $h_R$ be given by \eqref{eq:feedback}. For every weight $w$ satisfying \eqref{eq:weights} with $R_j=R$ and all $y\in H^1(\T^d)$,
\begin{equation}\label{eq:detestimate}
    -2D(y)+2(My,\ind h_R(y))_{L^2(\T^d)}
    \leq-R^2V(y)-D(y).
\end{equation}
Moreover, for every $y\in L^2(\T^d)$,
\begin{equation}\label{eq:costweighted}
    \|h_R(y)\|_{L^2(\mathcal O)}^2\leq R^4V(y).
\end{equation}
\end{lemma}

\begin{proof}
Take $R_*:=\max\left\{1,\frac{\log C_0}{a-2C_1}\right\}$. Then $C_0e^{2C_1R}\leq e^{aR}$ for $R\geq R_*$. By \eqref{eq:feedbackcost}, and since $w(k)=e^{aR}$ for $|k|\leq R$,
\begin{align}
    \|h_R(y)\|_{L^2(\mathcal O)}^2
    &\leq C_0R^4e^{2C_1R}\|P_Ry\|_{L^2}^2\notag\\
    &\leq R^4e^{aR}\|P_Ry\|_{L^2}^2=R^4V(P_Ry)\leq R^4V(y),\label{eq:feedbackcost-low}
\end{align}
which proves \eqref{eq:costweighted}.

Since $w(k)=e^{aR}$ for $|k|\leq R$ and $w(k)=1$ for $|k|>2R$, we have
\begin{equation}\label{eq:weighted-projections}
\begin{aligned}
    MP_Ry&=\sum_{|k|\leq R}w(k)y_ke_k=e^{aR}P_Ry,\\
    MQ_{2R}y&=\sum_{|k|>2R}w(k)y_ke_k=Q_{2R}y.
\end{aligned}
\end{equation}
Moreover, since $M$ is diagonal in the basis $(e_k)$, it is symmetric and commutes with $P_R$ and $Q_{2R}$. Combining \eqref{eq:force-decomposition} with \eqref{eq:weighted-projections}, and applying Young's inequality and the bound $\|h_R(y)\|_{L^2(\mathcal O)}^2\leq R^4V(P_Ry)$ from \eqref{eq:feedbackcost-low}, we obtain
\begin{equation}\label{eq:weighted-control-tail}
\begin{aligned}
    2(My,\ind h_R(y))_{L^2(\T^d)}
    &=-2R^2V(P_Ry)+2(Q_{2R}y,\ind h_R(y))_{L^2(\T^d)}\\
    &\leq-2R^2V(P_Ry)+R^2\|Q_{2R}y\|_{L^2}^2
       +R^{-2}\|h_R(y)\|_{L^2(\mathcal O)}^2\\
    &\leq-R^2V(P_Ry)+R^2\|Q_{2R}y\|_{L^2}^2.
\end{aligned}
\end{equation}
By \eqref{eq:weights}, $\|Q_{2R}y\|_{L^2}^2=V(Q_{2R}y)$. Moreover, definition \eqref{eq:fixed-energy} gives
\begin{equation}\label{eq:energy-projections}
    V(Q_Ry)=\sum_{R<|k|\leq2R}w(k)|y_k|^2+V(Q_{2R}y)\geq V(Q_{2R}y).
\end{equation}
Using \eqref{eq:energy-projections} in \eqref{eq:weighted-control-tail}, we conclude that
\begin{equation}\label{eq:weighted-control-term}
    2(My,\ind h_R(y))_{L^2(\T^d)}
    \leq-R^2V(P_Ry)+R^2V(Q_Ry).
\end{equation}

To estimate $D(y)$, we use its definition and the bound $\tau_k\geq4\pi^2R^2$ for $|k|>R$ to obtain
\begin{equation}\label{eq:high-frequency-dissipation}
\begin{aligned}
    D(y)&=\sum_{|k|\leq R}\tau_kw(k)|y_k|^2+D(Q_Ry)\geq D(Q_Ry)\\
    &\geq4\pi^2R^2V(Q_Ry)\geq2R^2V(Q_Ry).
\end{aligned}
\end{equation}
Combining \eqref{eq:weighted-control-term} and \eqref{eq:high-frequency-dissipation}, and using $V(y)=V(P_Ry)+V(Q_Ry)$, we obtain
\begin{align*}
    -2D(y)+2(My,\ind h_R(y))_{L^2(\T^d)}
    &\leq-2D(y)-R^2V(P_Ry)+R^2V(Q_Ry)\\
    &\leq -D(y)-R^2V(P_Ry)-R^2V(Q_Ry)\\
    &=-D(y)-R^2V(y).
\end{align*}
This proves \eqref{eq:detestimate} and completes the proof.
\end{proof}

\subsection{Proof of the stabilization estimate}

We are now in a position to prove \Cref{prop:stab}, the main result of this section.

\begin{proof}[Proof of \Cref{prop:stab}]
Let $R\geq R_*$, with $R_*$ as in \Cref{lem:det}, and assume that the weight $w$ satisfies \eqref{eq:fixed-weightedlip} with $\kappa\leq R^2/2$. Fix $0\leq s<b$ and an $\F_s$-measurable $y_s\in L^2(\Omega;L^2(\T^d))$, and let $y$ be the solution of \eqref{eq:closed} with $h_R$ given by \eqref{eq:feedback}. By \eqref{eq:fixed-weightedlip}, we have
\begin{equation}\label{eq:weighted-noise}
    \sum_{k\in\Z^d}V(g_k(y))\leq\kappa V(y),\qquad y\in L^2(\T^d).
\end{equation}
Combining this bound with \eqref{eq:detestimate} gives, for every $y\in H^1(\T^d)$,
\begin{equation}\label{eq:weighted-drift}
\begin{aligned}
    -2D(y)+2(My,\ind h_R(y))_{L^2(\T^d)}
       +\sum_{k\in\Z^d}V(g_k(y))
    &\leq-D(y)-(R^2-\kappa)V(y)\\
    &\leq-D(y)-\frac{R^2}{2}V(y).
\end{aligned}
\end{equation}

By the product rule,
\begin{equation*}
    d\big(e^{R^2(t-s)/2}V(y(t))\big)
    =e^{R^2(t-s)/2}\left[dV(y(t))+\frac{R^2}{2}V(y(t))\,dt\right].
\end{equation*}
Thus, substituting \eqref{eq:ito}, using \eqref{eq:weighted-drift} and integrating over $[s,t]$, we obtain
\begin{equation}\label{eq:energyineq}
    e^{R^2(t-s)/2}V(y(t))
       +\int_s^t e^{R^2(r-s)/2}D(y(r))\,dr
    \leq V(y_s)+\mathcal M(t),
\end{equation}
where
\begin{equation*}
    \mathcal M(t):=2\sum_{k\in\Z^d}\int_s^t e^{R^2(r-s)/2}
       (My(r),g_k(y(r)))_{L^2(\T^d)}\,d\beta_k(r).
\end{equation*}
By Cauchy--Schwarz, $|(My,z)_{L^2(\T^d)}|^2\leq V(y)V(z)$. Hence, by \eqref{eq:weighted-noise} and \eqref{eq:equivalence},
\begin{align*}
    &\E\left(4\int_s^b e^{R^2(r-s)}
       \sum_{k\in\Z^d}|(My(r),g_k(y(r)))_{L^2(\T^d)}|^2\,dr\right)^{1/2}\\
    &\quad\leq2e^{R^2(b-s)/2}\E\left(\kappa\int_s^b V(y(r))^2\,dr\right)^{1/2}\\
    &\quad\leq2e^{R^2(b-s)/2}\sqrt{\kappa(b-s)}\;\E\sup_{s\leq r\leq b}V(y(r))\\
    &\quad\leq2e^{R^2(b-s)/2}e^{aR}\sqrt{\kappa(b-s)}\;\E\sup_{s\leq r\leq b}\|y(r)\|_{L^2}^2<\infty.
\end{align*}
By \cite[Proposition~D.0.1(ii)]{LiuRockner2015}, $\mathcal M$ is a martingale and $\E\mathcal M(t)=0$ for every $t\in[s,b]$. Taking expectations in \eqref{eq:energyineq} yields
\begin{equation}\label{eq:weighted-energy-integrated}
    e^{R^2(t-s)/2}\E V(y(t))
       +\E\left(\int_s^t e^{R^2(r-s)/2} D(y(r))\,dr\right)
    \leq\E V(y_s).
\end{equation}
In particular, we obtain \eqref{eq:decay}. Using \eqref{eq:equivalence}, we also have
\begin{equation*}
    \E\|y(t)\|_{L^2}^2
    \leq\E V(y(t))
    \leq e^{aR}e^{-R^2(t-s)/2}\E\|y_s\|_{L^2}^2,
\end{equation*}
which proves \eqref{eq:decayunweighted}.

Finally, using Tonelli's theorem together with \eqref{eq:costweighted}, \eqref{eq:decay} and \eqref{eq:equivalence}, we obtain
\begin{align*}
    \E\int_s^b\|h_R(y(t))\|_{L^2(\mathcal O)}^2\,dt
    &=\int_s^b\E\|h_R(y(t))\|_{L^2(\mathcal O)}^2\,dt \leq R^4\int_s^b\E V(y(t))\,dt\\
    &\leq R^4\E V(y_s)\int_s^b e^{-R^2(t-s)/2}\,dt\\
    &\leq2R^2\E V(y_s)
       \leq2R^2e^{aR}\E\|y_s\|_{L^2}^2,
\end{align*}
which is \eqref{eq:coststage}. This ends the proof. 
\end{proof}

\section{Proof of the main controllability result}\label{sec:control}

In this section, we prove Theorem~\ref{thm:main} by concatenating the feedback controls obtained in Proposition~\ref{prop:stab} on a sequence of time intervals.

\begin{proof}[Proof of Theorem~\ref{thm:main}]
Fix $T>0$. We divide the proof into three steps.

By Assumption~\ref{ass:spectral}, there exists an integer $j_*\geq 0$ such that $R_j\geq R_*$ and $\kappa_j\leq R_j^2/2$ for every $j\geq j_*$, where $R_*$ is given by Proposition~\ref{prop:stab}. For each such $j$, let $h_j:L^2(\mathbb{T}^d)\to E_{2R_j}$ be the feedback \eqref{eq:feedback} with $R=R_j$. Proposition~\ref{prop:stab} applies with $w=w_j$ and $\kappa=\kappa_j$, giving \eqref{eq:decay}--\eqref{eq:coststage} for every $j\geq j_*$.

\emph{-- Step 1: Construction of the closed-loop solution.} Set $\Lambda:=\sup_{j\geq 0}R_{j+1}/R_j$, which is finite by \eqref{eq:scales}, and fix $\gamma\geq 2a+2(a+1)\Lambda$. The constant $\gamma$ is independent of $T$, and
\begin{equation}\label{eq:iteration-parameters}
\sigma:=\frac{\gamma}{2}-a>0, \qquad \sigma R_j\geq (a+1)R_{j+1}, \quad j\geq 0.
\end{equation}
Let $j_0$ be the smallest index $j_0>j_*$ such that
\begin{equation}\label{eq:startscale}
R_{j_0}\geq R_{j_*}+\frac{2\gamma}{T}.
\end{equation}
We define
\begin{equation}\label{eq:timegrid}
t_j:=T\left(1-\frac{R_{j_0}}{R_j}\right), \qquad I_j=[t_j,t_{j+1}), \quad j\geq j_0.
\end{equation}
Then $t_{j_0}=0$, $t_j\uparrow T$ and $[0,T)=\bigcup_{j\geq j_0}I_j$, with pairwise disjoint intervals. Moreover, \eqref{eq:scales} and \eqref{eq:startscale} give
\begin{equation}\label{eq:interval-length}
t_{j+1}-t_j=\frac{TR_{j_0}}{R_j}\left(1-\frac{R_j}{R_{j+1}}\right)\geq \frac{TR_{j_0}}{2R_j}\geq \frac{\gamma}{R_j}.
\end{equation}
Thus each interval $I_j$ is long enough for the decay factor $e^{-R_j^2(t_{j+1}-t_j)/2}\leq e^{-\gamma R_j/2}$ in \eqref{eq:decayunweighted} to absorb the factor $e^{aR_j}$.

For $j\geq j_0$, we define the state and control on $[t_j,t_{j+1}]$ recursively by
\begin{equation}\label{eq:stage}
\begin{cases}
dy^{(j)}-\Delta y^{(j)}\,dt=\mathbf{1}_{\mathcal{O}}h^{(j)}\,dt+\displaystyle\sum_{k\in\mathbb{Z}^d}g_k(y^{(j)})\,d\beta_k(t), & t_j<t<t_{j+1},\\[2mm]
h^{(j)}(t):=h_j(y^{(j)}(t))|_{\mathcal{O}}, &\\[1mm]
y^{(j)}(t_j)=
\begin{cases}
y_0, & j=j_0,\\
y^{(j-1)}(t_j), & j>j_0.
\end{cases} &
\end{cases}
\end{equation}
The map $v\mapsto \mathbf{1}_{\mathcal{O}}h_j(v)$ is bounded and linear on $L^2(\mathbb{T}^d)$, hence globally Lipschitz. For $j=j_0$, Proposition~\ref{prop:wp} and Remark~\ref{rem:initial-time}, with $F(v)=\mathbf{1}_{\mathcal{O}}h_{j_0}(v)$ and $f=0$, give a unique adapted solution satisfying
\begin{equation}\label{eq:interval-regularity}
y^{(j)}\in L^2(\Omega;C([t_j,t_{j+1}];L^2(\mathbb{T}^d)))\cap L^2(\Omega;L^2(t_j,t_{j+1};H^1(\mathbb{T}^d)))
\end{equation}
with $j=j_0$. Suppose now that $j>j_0$ and that $y^{(j-1)}$ has been constructed on $[t_{j-1},t_j]$ with this regularity. Its value at $t_j$ is $\mathcal{F}_{t_j}$-measurable and
\[
\mathbb{E}\|y^{(j-1)}(t_j)\|^2_{L^2}\leq \mathbb{E}\sup_{t_{j-1}\leq t\leq t_j}\|y^{(j-1)}(t)\|^2_{L^2}<\infty.
\]
We can therefore apply Proposition~\ref{prop:wp} and Remark~\ref{rem:initial-time} with $s=t_j$ and initial datum $y^{(j-1)}(t_j)$, and restrict the solution to $[t_j,t_{j+1}]$, to obtain $y^{(j)}$ satisfying \eqref{eq:interval-regularity}. This constructs the family in \eqref{eq:stage} by induction. For every $j\geq j_0$, the process $y^{(j)}$ is the solution of \eqref{eq:closed} with $R=R_j$, $s=t_j$ and $b=t_{j+1}$, so Proposition~\ref{prop:stab} applies to it.

Since $h_j$ is bounded and linear, \eqref{eq:interval-regularity} also gives
\[
h^{(j)}\in L^2(\Omega;C([t_j,t_{j+1}];L^2(\mathcal{O}))),
\]
and $h^{(j)}$ is adapted. We now concatenate the states by setting
\begin{equation}\label{eq:concatenated}
y(t):=y^{(j)}(t), \qquad t\in I_j, \quad j\geq j_0,
\end{equation}
which defines $y$ on $[0,T)$, and define the control on $[0,T]$ by
\begin{equation}\label{eq:globalcontrol}
h(t):=
\begin{cases}
h^{(j)}(t), & t\in I_j, \quad j\geq j_0,\\
0, & t=T.
\end{cases}
\end{equation}
The initial conditions in \eqref{eq:stage} ensure that $y^{(j-1)}(t_j)=y^{(j)}(t_j)$ for every $j>j_0$. Since each $y^{(j)}$ has continuous trajectories outside a null set, and there are countably many of them, $y$ has almost surely continuous trajectories on each $[0,t_m]$, and it is adapted. Using the regularity of $y^{(j)}$ on $[t_j,t_{j+1}]$ stated in \eqref{eq:interval-regularity}, for $j_0\leq j<m$, we obtain
\begin{equation}\label{eq:concatenated-regularity}
y\in L^2(\Omega;C([0,t_m];L^2(\mathbb{T}^d)))\cap L^2(\Omega;L^2(0,t_m;H^1(\mathbb{T}^d))), \qquad m>j_0.
\end{equation}
Moreover, $h(t)=\sum_{j\geq j_0}\mathbf{1}_{I_j}(t)h^{(j)}(t)$ for $t\in[0,T)$, where each $h^{(j)}$ is adapted and continuous on $[t_j,t_{j+1}]$ and the intervals $I_j$ are deterministic. Hence $h$ is progressively measurable and belongs to $L^2(\Omega;L^2(0,t_m;L^2(\mathcal{O})))$ for every $m>j_0$. We next prove its square integrability on the whole interval $[0,T]$.

\emph{-- Step 2: Decay of the solution and estimate of the control.} Applying \eqref{eq:decayunweighted} to $y^{(j)}$ with $s=t_j$, and using $y(t_j)=y^{(j)}(t_j)$ and $y(t_{j+1})=y^{(j)}(t_{j+1})$, together with \eqref{eq:interval-length} and \eqref{eq:iteration-parameters}, gives
\[
\begin{aligned}
\mathbb{E}\|y(t_{j+1})\|^2_{L^2}&\leq e^{aR_j}e^{-R_j^2(t_{j+1}-t_j)/2}\,\mathbb{E}\|y(t_j)\|^2_{L^2}\\
&\leq e^{aR_j}e^{-\gamma R_j/2}\,\mathbb{E}\|y(t_j)\|^2_{L^2}=\,e^{-\sigma R_j}\,\mathbb{E}\|y(t_j)\|^2_{L^2}.
\end{aligned}
\]
Iterating this estimate, we obtain
\begin{equation}\label{eq:decaynodes}
\mathbb{E}\|y(t_j)\|^2_{L^2}\leq \exp\Big(-\sigma\sum_{i=j_0}^{j-1}R_i\Big)\,\mathbb{E}\|y_0\|^2_{L^2}, \qquad j\geq j_0,
\end{equation}
where the sum is zero for $j=j_0$. For $j>j_0$, \eqref{eq:iteration-parameters} gives $\sigma\sum_{i=j_0}^{j-1}R_i\geq \sigma R_{j-1}\geq (a+1)R_j$. Consequently,
\begin{equation}\label{eq:decaynodes2}
\mathbb{E}\|y(t_j)\|^2_{L^2}\leq e^{-(a+1)R_j}\,\mathbb{E}\|y_0\|^2_{L^2}, \qquad j>j_0.
\end{equation}
In particular, $y(t_j)\to 0$ in $L^2(\Omega;L^2(\mathbb{T}^d))$. The extra factor $e^{-R_j}$ in \eqref{eq:decaynodes2} compensates the factor $e^{aR_j}$ in the cost estimate \eqref{eq:coststage}.

By Tonelli's theorem, \eqref{eq:coststage} and \eqref{eq:decaynodes2},
\[
\begin{aligned}
\mathbb{E}\int_0^T\|h(t)\|^2_{L^2(\mathcal{O})}\,dt&=\sum_{j\geq j_0}\mathbb{E}\int_{t_j}^{t_{j+1}}\|h^{(j)}(t)\|^2_{L^2(\mathcal{O})}\,dt\\
&\leq 2\Big(R_{j_0}^2e^{aR_{j_0}}+\sum_{j>j_0}R_j^2e^{-R_j}\Big)\,\mathbb{E}\|y_0\|^2_{L^2}.
\end{aligned}
\]
Since $r^2e^{-r}\leq Ce^{-r/2}$ for $r\geq 1$ and $R_{j_0+m}\geq 2^mR_{j_0}\geq 2^m$, we have
\[
\sum_{j>j_0}R_j^2e^{-R_j}\leq C\sum_{m\geq 1}e^{-2^{m-1}}<\infty,
\]
uniformly in $j_0$. Therefore, since $R_{j_0}\geq 1$,
\begin{equation}\label{eq:costglobal}
\mathbb{E}\int_0^T\|h(t)\|^2_{L^2(\mathcal{O})}\,dt\leq Ce^{CR_{j_0}}\,\mathbb{E}\|y_0\|^2_{L^2},
\end{equation}
where $C>0$ depends only on $a$. In particular, $C$ is independent of $T$ and $j_0$.
By the choice of $j_0$ in \eqref{eq:startscale}, we have
\[
R_{j_0-1}<R_{j_*}+\frac{2\gamma}{T}.
\]
Indeed, this is immediate if $j_0-1=j_*$, and otherwise it follows from the minimality of $j_0$. Using the definition of $\Lambda$, we obtain
\[
R_{j_0}\leq \Lambda\Big(R_{j_*}+\frac{2\gamma}{T}\Big).
\]
Since $R_{j_*}$, $\Lambda$ and $\gamma$ are independent of $T$, substituting this bound into \eqref{eq:costglobal} gives
\[
\mathbb{E}\int_0^T\|h(t)\|^2_{L^2(\mathcal{O})}\,dt\leq Ce^{C\Lambda R_{j_*}}e^{2C\Lambda\gamma/T}\,\mathbb{E}\|y_0\|^2_{L^2},
\]
which is \eqref{eq:costmain}, after renaming the constant.

\emph{-- Step 3: Identification of the global solution and null controllability.} By Step~2, the control $h$ belongs to $L^2(\Omega;L^2(0,T;L^2(\mathcal{O})))$. Proposition~\ref{prop:wp}, with $F=0$ and $f=\mathbf{1}_{\mathcal{O}}h$, gives a unique weak solution
\[
\widetilde{y}\in L^2(\Omega;C([0,T];L^2(\mathbb{T}^d)))\cap L^2(\Omega;L^2(0,T;H^1(\mathbb{T}^d)))
\]
of \eqref{eq:system} with initial datum $y_0$. We show that $\widetilde{y}$ coincides with the process \eqref{eq:concatenated} on $[0,T)$.

Fix $m>j_0$ and $\varphi\in H^1(\mathbb{T}^d)$. For $i=j_0,\dots,m-1$, the weak formulation of \eqref{eq:stage} (that is, \eqref{eq:weak-general-heat} on $[t_i,t_{i+1}]$ with $F=\mathbf{1}_{\mathcal{O}}h_i$ and $f=0$; see Remark~\ref{rem:initial-time}) gives, almost surely for every $r\in[t_i,t_{i+1}]$,
\begin{equation}\label{eq:weak-stage}
\begin{aligned}
(y^{(i)}(r)-y^{(i)}(t_i),\varphi)_{L^2(\mathbb{T}^d)}={}&-\int_{t_i}^r(\nabla y^{(i)}(s),\nabla\varphi)_{L^2(\mathbb{T}^d)}\,ds+\int_{t_i}^r(\mathbf{1}_{\mathcal{O}}h^{(i)}(s),\varphi)_{L^2(\mathbb{T}^d)}\,ds\\
&+\sum_{k\in\mathbb{Z}^d}\int_{t_i}^r(g_k(y^{(i)}(s)),\varphi)_{L^2(\mathbb{T}^d)}\,d\beta_k(s).
\end{aligned}
\end{equation}
Let $t\in[t_j,t_{j+1}]$, where $j_0\leq j\leq m-1$. We take $r=t_{i+1}$ for $i<j$ and $r=t$ for $i=j$ in \eqref{eq:weak-stage}. By \eqref{eq:stage}, \eqref{eq:concatenated} and \eqref{eq:globalcontrol}, we have $y=y^{(i)}$ on the closed interval $[t_i,t_{i+1}]$ and $h=h^{(i)}$ on $[t_i,t_{i+1})$. Hence the integrands in \eqref{eq:weak-stage} coincide with those of $y$ and $h$, except at finitely many times. Adding these identities and using the additivity of the deterministic and stochastic integrals yields
\begin{equation}\label{eq:weak-concatenated}
\begin{aligned}
(y(t)-y_0,\varphi)_{L^2(\mathbb{T}^d)}&=\sum_{i=j_0}^{j-1}(y(t_{i+1})-y(t_i),\varphi)_{L^2(\mathbb{T}^d)}+(y(t)-y(t_j),\varphi)_{L^2(\mathbb{T}^d)}\\
&=-\int_0^t(\nabla y(s),\nabla\varphi)_{L^2(\mathbb{T}^d)}\,ds+\int_0^t(\mathbf{1}_{\mathcal{O}}h(s),\varphi)_{L^2(\mathbb{T}^d)}\,ds\\
&\quad+\sum_{k\in\mathbb{Z}^d}\int_0^t(g_k(y(s)),\varphi)_{L^2(\mathbb{T}^d)}\,d\beta_k(s).
\end{aligned}
\end{equation}
Since only finitely many intervals are involved, \eqref{eq:weak-concatenated} holds almost surely for all $t\in[0,t_m]$ simultaneously.

Together with \eqref{eq:concatenated-regularity} and the adaptedness of $y$, identity \eqref{eq:weak-concatenated} shows that the restriction of $y$ to $[0,t_m]$ is a weak solution of \eqref{eq:system} on $[0,t_m]$ with control $h$. By the uniqueness in Proposition~\ref{prop:wp}, applied with $T$ replaced by $t_m$,
\[
\mathbb{E}\sup_{0\leq t\leq t_m}\|\widetilde{y}(t)-y(t)\|^2_{L^2}=0.
\]
In particular, $\widetilde{y}(t_j)=y(t_j)$ almost surely for every $j>j_0$. Since $\widetilde{y}$ has continuous trajectories and $t_j\uparrow T$, Fatou's lemma and \eqref{eq:decaynodes2} give
\[
\mathbb{E}\|\widetilde{y}(T)\|^2_{L^2}\leq \liminf_{j\to\infty}\mathbb{E}\|\widetilde{y}(t_j)\|^2_{L^2}=\liminf_{j\to\infty}\mathbb{E}\|y(t_j)\|^2_{L^2}=0.
\]
Hence $\widetilde{y}(T)=0$ almost surely. Thus $h$ is a progressively measurable control in $L^2(\Omega;L^2(0,T;L^2(\mathcal{O})))$, the corresponding solution $\widetilde{y}$ of \eqref{eq:system} satisfies $\widetilde{y}(T)=0$ almost surely, and $h$ satisfies \eqref{eq:costmain} by Step~2. This ends the proof.
\end{proof}

\section{Examples of admissible noises}\label{sec:noise-examples}

The examples in this section show that \Cref{ass:spectral} is compatible with spatial multiplication, nonlinear dependence on Fourier coordinates and interactions within frequency blocks. We consider five families of diffusion coefficients to which Theorem~\ref{thm:main} applies. In each case, we verify \eqref{eq:lip}--\eqref{eq:zero} and construct scales $(R_j)_j$ satisfying \eqref{eq:scales} and weights $w_j$ satisfying \eqref{eq:weights} for which \eqref{eq:weightedlip} holds with $\kappa_j=o(R_j^2)$, as required by Assumption~\ref{ass:spectral}.

The difference between the families lies in how we obtain \eqref{eq:weightedlip}: from diagonal dependence, comparison of weights at different frequencies, or weights that are constant on groups of modes. Some families admit constants independent of $j$, while others allow $\kappa_j$ to grow with the spectral scale. Table~\ref{tab:noise-families} presents our main examples, their conditions and weighted estimates, together with the main features of the corresponding noises.

We first introduce the notation and conditions used in the table and in the following sections. Let $a>2C_1$ be as in Section~\ref{sec:intro}, where $C_1$ is the constant in \eqref{eq:spectral}. Using the real Fourier coefficients in \eqref{eq:fourier-data}, for $b\in L^2(\T^d)$ we set
\begin{equation}\label{eq:noise-fourier-size}
    [0,\infty]\ni\mathcal{B}_a(b)=\sum_{m\in\Z^d}|b_m|e^{a|m|/2},
    \qquad b_m=(b,e_m)_{L^2(\T^d)}.
\end{equation}
This quantity is used for spatial multipliers in Section~\ref{sec:noise-multipliers}.

To describe interactions within frequency blocks, let $B\geq2$ be an integer and define the orthogonal projections on $L^2(\T^d)$
\begin{equation}\label{eq:noise-frequency-blocks}
    \delta_{-1}=P_1,\qquad
    \delta_q=P_{B^{q+1}}-P_{B^q},\quad q\geq0.
\end{equation}
For $B=2$, these are the dyadic blocks.

In the following conditions, $L_0>0$ denotes a constant that may differ from one family to another. For Sections~\ref{sec:noise-diagonal} and~\ref{sec:noise-transfers}, let us consider scalar functions $f_k:\R\to\R$ satisfying, for all $r,s\in\R$ and all $k\in\Z^d$,
\begin{equation}\label{eq:noise-scalar-lipschitz}
    f_k(0)=0,\qquad
    |f_k(r)-f_k(s)|
    \leq L_0|r-s|.
\end{equation}
For Section~\ref{sec:noise-blocks}, let us consider functions $F_q:\operatorname{Ran}\delta_q\to\operatorname{Ran}\delta_q$, $q\geq-1$, satisfying, for all $q\geq-1$,
\begin{equation}\label{eq:noise-block-lipschitz}
    F_q(0)=0,\qquad
    \|F_q(u)-F_q(v)\|_{L^2}\leq L_0\|u-v\|_{L^2},
    \qquad u,v\in\operatorname{Ran}\delta_q.
\end{equation}
Finally, for Section~\ref{sec:noise-low-modes}, fix $N\geq1$ and let $F_k:E_N\to L^2(\T^d)$, $k\in\Z^d$, satisfy
\begin{equation}\label{eq:noise-low-mode-lipschitz}
    F_k(0)=0,\qquad
    \sum_{k\in\Z^d}\|F_k(u)-F_k(v)\|_{L^2}^2
    \leq L_0^2\|u-v\|_{L^2}^2,
    \qquad u,v\in E_N.
\end{equation}

\smallskip
\begin{center}
{
\refstepcounter{table}\label{tab:noise-families}
\tablename~\thetable: Some families of admissible noise coefficients.
\par}
\medskip
\begingroup
\small
\setlength{\tabcolsep}{5pt}
\renewcommand{\arraystretch}{1.18}
\begin{tabular}{@{}p{\dimexpr0.19\linewidth-2\tabcolsep\relax}p{\dimexpr0.41\linewidth-2\tabcolsep\relax}p{0.40\linewidth}@{}}
\hline
\textbf{Family}
&
\textbf{Coefficients and conditions}
&
\textbf{Weighted estimate and properties}
\tabularnewline[0.6ex]
\hline
\raggedright Linear and nonlinear diagonal noise
&
\raggedright
$g_k(y)=f_k(y_k)e_k$, with $f_k$ satisfying \eqref{eq:noise-scalar-lipschitz}.
\par\smallskip
For example, $f_k(r)=\mu_kr$ and $f_k(r)=\mu_k\sin r$, with $(\mu_k)_k$ bounded.
&
\raggedright
$\kappa_j=\kappa:=L_0^2$ for any weights satisfying \eqref{eq:weights}.
\par\smallskip
Infinitely many Fourier modes may be forced. The amplitudes $(\mu_k)_k$ only need to be bounded. 
\tabularnewline[1ex]
\hline
\raggedright Spatial multiplication operators
&
\raggedright
$g_k(y)=b_ky$, with $b_k\in L^2(\T^d)$ real and $\sum_k \mathcal{B}_a(b_k)^2<\infty$.
\par\smallskip
As a particular example, $b_k=\mu_ke_k$ with $\sum_k\mu_k^2e^{a|k|}<\infty$. 
&
\raggedright
The weights \eqref{eq:linearweights} give $\kappa_j=\kappa:=2\sum_k \mathcal{B}_a(b_k)^2$.
\par\smallskip
The coefficients act on the whole state and may couple Fourier modes. The family includes spatially correlated multiplicative noise driven by infinitely many Brownian motions.
\tabularnewline[1ex]
\hline
\raggedright Transfers between Fourier modes
&
\raggedright
$g_k(y)=f_k(y_k)e_{\pi(k)}$, where $\pi:\Z^d\to\Z^d$ satisfies different conditions detailed in \Cref{sec:noise-transfers}.
\par\smallskip
&
\raggedright
Depending on $\pi$, the constants $\kappa_j$ may be independent of $j$ or grow with $R_j$.
\par\smallskip
A mode may be generated from other coordinates.
\tabularnewline[1ex]
\hline
\raggedright Dependence on finitely many low modes
&
\raggedright
$g_k(y)=F_k(P_Ny)$, with $F_k$ satisfying \eqref{eq:noise-low-mode-lipschitz}.
&
\raggedright
For $R_0\geq N$, any weights satisfying \eqref{eq:weights} give $\kappa_j=L_0^2$.
\par\smallskip
Nonlinear dependence on finitely many coordinates.
\tabularnewline[1ex]
\hline
\raggedright Possibly nonlinear interactions within frequency blocks
&
\raggedright
$g_q(y)=F_q(\delta_qy)$, $q\geq-1$, with $F_q$ satisfying \eqref{eq:noise-block-lipschitz}.
&
\raggedright
For $R_j=B^j$, weights constant on the blocks give $\kappa_j=L_0^2$.
\par\smallskip
Nonlinear interactions over growing frequency ranges, with a uniform Lipschitz bound.
\tabularnewline[1ex]
\hline
\end{tabular}
\endgroup
\end{center}
\smallskip

In the following subsections, we discuss each family in Table~\ref{tab:noise-families} in the order presented and verify the corresponding weighted estimates.


\subsection{Linear and nonlinear diagonal noise}\label{sec:noise-diagonal}

We begin with diagonal noise, for which each Brownian motion acts on a single Fourier mode, with an amplitude depending only on the corresponding coordinate of the state. Let $f_k$ satisfy \eqref{eq:noise-scalar-lipschitz} and define, for $y\in L^2(\T^d)$,
\begin{equation}\label{eq:noise-diagonal-coefficients}
    g_k(y)=f_k(y_k)e_k,\qquad k\in\Z^d.
\end{equation}
For $y,z\in L^2(\T^d)$, set $v=y-z$. Definition \eqref{eq:noise-diagonal-coefficients} and orthonormality give
\begin{align*}
    \sum_k\|g_k(y)-g_k(z)\|_{L^2}^2
    &=\sum_k|f_k(y_k)-f_k(z_k)|^2\leq L_0^2\sum_k|v_k|^2=L_0^2\|v\|_{L^2}^2.
\end{align*}
Thus \eqref{eq:lip} holds with $L=L_0$, and \eqref{eq:zero} follows from $f_k(0)=0$.

Similarly, using  $f_k(0)=0$, we have that for any weights satisfying \eqref{eq:weights}
\begin{align}\label{eq:noise-diagonal-weighted}
    \sum_k V_j\bigl(g_k(y)\bigr)
    &=\sum_k w_j(k)|f_k(y_k)|^2\leq L_0^2\sum_k w_j(k)|y_k|^2
      =L_0^2V_j(y).
\end{align}
In \eqref{eq:noise-diagonal-weighted}, each coordinate and its image receive the same weight $w_j(k)$. Hence \eqref{eq:weightedlip} holds with $\kappa_j=L_0^2$ for any scales satisfying \eqref{eq:scales}, independently of the choice of the weights on $(R_j,2R_j)$. Since $\kappa_j$ is independent of $j$ and $R_j\to\infty$ by \eqref{eq:scales}, condition \eqref{eq:smallness} also holds. Therefore Assumption~\ref{ass:spectral} is satisfied.

For a bounded real sequence $(\mu_k)_k$, the choice $f_k(r)=\mu_kr$ gives
\begin{equation}\label{eq:noise-diagonal-examples}
    g_k(y)=\mu_k y_ke_k.
\end{equation}
Here $\kappa_j=\sup_k|\mu_k|^2$. Note that the amplitudes $(\mu_k)_k$ only need to be bounded. In particular, $\mu_k=1$ for every $k$ is admissible.

The linear noise in \eqref{eq:noise-diagonal-examples} was treated in \cite{HSLBP2026} for the Dirichlet Laplacian, under the same boundedness assumption on the amplitudes $(\mu_k)_k$. Here we extend the diagonal case to amplitudes depending nonlinearly on the corresponding Fourier coefficient of the state. Examples of such nonlinear dependence on individual modal amplitudes can be seen in \cite{MannaSritharanSundar2009}.

\subsection{Spatial multiplication operators}\label{sec:noise-multipliers}

We next consider diffusion coefficients acting by pointwise multiplication
\begin{equation}\label{eq:noise-multiplier-coefficients}
    g_k(y)=b_ky,\qquad y\in L^2(\T^d),\quad k\in\Z^d,
\end{equation}
where the functions $b_k\in L^2(\T^d)$ are real. Each coefficient in \eqref{eq:noise-multiplier-coefficients} acts on the whole state, and the Fourier modes of $b_k$ determine which frequencies can be generated by multiplication. We assume
\begin{equation}\label{eq:noise-multiplier-condition}
    \sum_{k\in\Z^d}\mathcal{B}_a(b_k)^2<\infty,
\end{equation}
where $\mathcal{B}_a$ is defined in \eqref{eq:noise-fourier-size}. For each $k$, condition \eqref{eq:noise-multiplier-condition} gives $\sum_m|(b_k)_m|\leq \mathcal{B}_a(b_k)<\infty$. Hence the Fourier series of $b_k$ converges absolutely and uniformly, and
\begin{equation}\label{eq:noise-multiplier-sup-bound}
    \|b_k\|_{L^\infty}
    \leq\sum_m|(b_k)_m|\|e_m\|_{L^\infty}
    \leq\sqrt2\sum_m|(b_k)_m|
    \leq\sqrt2 \mathcal{B}_a(b_k).
\end{equation}
It follows from \eqref{eq:noise-multiplier-sup-bound} that each $g_k:L^2(\T^d)\to L^2(\T^d)$ is well defined and that \eqref{eq:lip} holds with $L^2=2\sum_k\mathcal{B}_a(b_k)^2$. Moreover, $g_k(0)=0$.

To verify \eqref{eq:weightedlip}, we take the weights \eqref{eq:linearweights} and any scales satisfying \eqref{eq:scales}. For $b,v\in L^2(\T^d)$ with $\mathcal{B}_a(b)<\infty$, we write $bv=\sum_m b_me_mv$, where the series converges in $L^2(\T^d)$ since $\sum_m|b_m|\|e_mv\|_{L^2}\leq\sqrt{2}\,\mathcal{B}_a(b)\|v\|_{L^2}$. We will estimate $V_j(bv)^{1/2}$ in terms of $V_j(e_mv)^{1/2}$. For ease of computation, we use the complex Fourier coefficients of $v$, that is, the coefficients of $v$ in the orthonormal basis $(e^{2\pi in\cdot x})_{n\in\Z^d}$. In our notation, they are given by
\begin{equation}\label{eq:noise-multiplier-coordinates}
    \widehat v(0)=v_0,\qquad
    \widehat v(n)=\frac{v_{-n}-iv_n}{\sqrt2},\qquad
    \widehat v(-n)=\overline{\widehat v(n)},\quad n\in\Z^d_+.
\end{equation}
Since $w_j(n)=w_j(-n)$, \eqref{eq:noise-multiplier-coordinates} gives
\begin{align}\label{eq:noise-multiplier-complex-energy}
    V_j(v)
    &=w_j(0)|v_0|^2+\sum_{n\in\Z^d_+}w_j(n)
       \bigl(|v_n|^2+|v_{-n}|^2\bigr)\notag\\
    &=\sum_{n\in\Z^d}w_j(n)|\widehat v(n)|^2.
\end{align}
The definition of $w_j$ in \eqref{eq:linearweights} gives, for $n,m\in\Z^d$,
\begin{equation}\label{eq:noise-multiplier-weight-shift}
    w_j(n+m)\leq e^{a|m|}w_j(n),
    \qquad w_j(n-m)\leq e^{a|m|}w_j(n).
\end{equation}
For a cosine mode, that is, $m\in\Z^d_-$, the identity $\sqrt{2}\cos\theta=(e^{i\theta}+e^{-i\theta})/\sqrt{2}$ gives $\widehat{e_mv}(n)=\big(\widehat{v}(n-m)+\widehat{v}(n+m)\big)/\sqrt{2}$. Hence \eqref{eq:noise-multiplier-complex-energy} and \eqref{eq:noise-multiplier-weight-shift} give
\begin{align}\label{eq:noise-multiplier-mode-bound}
    V_j(e_mv)
    &=\frac12\sum_{n\in\Z^d}w_j(n)
       |\widehat v(n-m)+\widehat v(n+m)|^2\notag\\
    &\leq\sum_{n\in\Z^d}w_j(n)
       \bigl(|\widehat v(n-m)|^2+|\widehat v(n+m)|^2\bigr)\notag\\
    &=\sum_{n\in\Z^d}
       \bigl(w_j(n+m)+w_j(n-m)\bigr)|\widehat v(n)|^2\notag\\
    &\leq2e^{a|m|}\sum_{n\in\Z^d}w_j(n)|\widehat v(n)|^2
     =2e^{a|m|}V_j(v).
\end{align}
For a sine mode, that is, $m\in\Z^d_+$, the sum inside the modulus in the first line of \eqref{eq:noise-multiplier-mode-bound} is replaced by a difference, giving the same bound. It also holds for $m=0$, since $e_0=1$.

Since $V_j^{1/2}$ is a norm equivalent to the $L^2$ norm and the series $\sum_m b_me_mv$ converges in $L^2(\T^d)$, the triangle inequality and \eqref{eq:noise-multiplier-mode-bound} give
\begin{align}\label{eq:noise-multiplier-profile-bound}
    V_j(bv)^{1/2}
    &=V_j\!\left(\sum_m b_me_mv\right)^{1/2}
     \leq\sum_m|b_m|V_j(e_mv)^{1/2}\notag\\
    &\leq\sqrt2\left(\sum_m|b_m|e^{a|m|/2}\right)V_j(v)^{1/2}
     =\sqrt2 \mathcal{B}_a(b)V_j(v)^{1/2}.
\end{align}
Consequently, for $y\in L^2(\T^d)$,
\begin{align}\label{eq:noise-multipliers-weighted}
    \sum_kV_j\bigl(g_k(y)\bigr)
    &=\sum_kV_j\bigl(b_ky\bigr)\leq2\left(\sum_k\mathcal{B}_a(b_k)^2\right)V_j(y).
\end{align}
Thus \eqref{eq:weightedlip} holds with $\kappa_j=2\sum_k\mathcal{B}_a(b_k)^2$, which is finite by \eqref{eq:noise-multiplier-condition} and independent of $j$. Hence \eqref{eq:smallness} also holds, and Assumption~\ref{ass:spectral} is satisfied.

Let us first examine the consequence for a single Brownian motion, with coefficient $g(y)=by$. Here \eqref{eq:noise-multiplier-condition} reduces to $\mathcal{B}_a(b)<\infty$. Every real trigonometric polynomial satisfies this condition, with no restriction on its degree or the size of its coefficients. For instance, $b(x)=\cos(2\pi x)$ on $\T$ gives $\mathcal{B}_a(b)=e^{a/2}/\sqrt2$ and $\kappa_j=e^a$, as in \eqref{eq:intro-cosine-weighted}. More generally, if each $b_k$ has Fourier support in a fixed ball of radius $M$, the Cauchy--Schwarz inequality gives $\mathcal{B}_a(b_k)\leq e^{aM/2}\big(\#\{m:|m|\leq M\}\big)^{1/2}\|b_k\|_{L^2}$, so \eqref{eq:noise-multiplier-condition} holds whenever $\sum_k\|b_k\|^2_{L^2}<\infty$.

We can also allow functions $b_k$ at arbitrarily high frequencies, provided that their amplitudes decay. To see this, take
\begin{equation}\label{eq:noise-fourier-multipliers}
    b_k=\mu_ke_k,\qquad
    \sum_{k\in\Z^d}\mu_k^2e^{a|k|}<\infty.
\end{equation}
In this case, $\mathcal{B}_a(\mu_ke_k)=|\mu_k|e^{a|k|/2}$ and \eqref{eq:noise-multipliers-weighted} gives $\kappa_j=2\sum_k\mu_k^2e^{a|k|}$. For this family, $\sum_k\mu_k^2<\infty$ already ensures \eqref{eq:lip}, with $L^2=2\sum_k\mu_k^2$. The stronger condition in \eqref{eq:noise-fourier-multipliers} accounts for the loss caused by each spatial frequency in the weighted estimate.

The coefficients in \eqref{eq:noise-fourier-multipliers} give the classical form $y\,dW_Q$, where
\begin{equation}\label{eq:noise-spatial-wiener}
    W_Q(t)=\sum_{k\in\Z^d}\mu_k\beta_k(t)e_k
\end{equation}
is an $L^2(\T^d)$-valued $Q$-Wiener process with covariance operator $Q:L^2(\T^d)\to L^2(\T^d)$ given by $Qe_k=\mu_k^2e_k$. The series converges in $L^2(\Omega;L^2(\T^d))$ since $\sum_k\mu_k^2<\infty$, and $y\,dW_Q=\sum_k g_k(y)\,d\beta_k$. The term $y\,dW_Q$ models spatially correlated fluctuations with amplitude proportional to the local state, a type of multiplicative noise that arises in a wide range of models in biology and fluid dynamics \cite{HausenblasMukherjeeTran2022,NguyenYin2021,HausenblasPanda2022,KelkelSurulescu2010,FaugerasInglis2015,GlattHoltzVicol2014}.

The diagonal form of $Q$ concerns the covariance of the driving process. It does not imply that the diffusion coefficients in \eqref{eq:noise-multiplier-coefficients} act separately on each Fourier coordinate, as in \eqref{eq:noise-diagonal-coefficients}. Indeed, $g_k(e_0)=\mu_ke_k$, so even a constant state generates every mode with nonzero amplitude.

Note also that the covariance assumptions used for well-posedness in these models can be weaker than \eqref{eq:noise-fourier-multipliers}. For instance, \cite[condition~(2.14)]{KelkelSurulescu2010} assumes bounded covariance kernels. Here the exponential Fourier decay in \eqref{eq:noise-fourier-multipliers}, which is stronger than $\sum_k\mu_k^2<\infty$, gives the weighted estimate \eqref{eq:noise-multipliers-weighted} with a constant independent of $j$, and hence null controllability by Theorem~\ref{thm:main}.

An explicit covariance satisfying \eqref{eq:noise-fourier-multipliers} is obtained by choosing
\begin{equation}\label{eq:noise-gaussian-covariance}
    \mu_k^2=e^{-\eta|k|^2},\qquad \eta>0,
\end{equation}
that is, $Q=e^{\eta\Delta/(4\pi^2)}$. For every $\eta>0$, the decay in \eqref{eq:noise-gaussian-covariance} gives $\sum_k e^{-\eta|k|^2+a|k|}<\infty$ for any $a>0$, in particular for the constant $a$ fixed in Section~\ref{sec:intro}. Thus Theorem~\ref{thm:main} applies to a spatially correlated multiplicative noise acting in every Fourier frequency, with $\kappa_j$ independent of $j$.

\begin{rmk}\label{rem:noise-analytic-multipliers}
For a single spatial multiplier, we compare \eqref{eq:noise-multiplier-condition} with \cite{LuWang2026}. There, the equation is driven by one Brownian motion, and the coefficient may depend on time and the random parameter, with any uniform positive width of spatial analyticity. Proposition~5.1 of \cite{LuWang2026} also gives an exponential Fourier criterion for their analytic class. In our setting, the condition $\mathcal{B}_a(b)<\infty$ implies that $b$ extends analytically to the set $\{z\in\mathbb{C}^d:|\operatorname{Im}z|<a/(4\pi)\}$, since $|e^{2\pi i m\cdot(x+iy)}|\leq e^{2\pi|m||y|}$. Since $a>2C_1$, where $C_1$ comes from \eqref{eq:spectral}, the width of this strip is bounded from below in terms of $\mathcal{O}$. The results are complementary: their condition admits a wider class of individual analytic multipliers, which may also depend on time and on the random parameter, while \eqref{eq:noise-multipliers-weighted} allows infinitely many independent Brownian motions with distinct spatial multipliers.
\end{rmk}

\subsection{Transfers between Fourier modes}\label{sec:noise-transfers}

We now allow a noise amplitude depending on a single Fourier coordinate to take values in a different mode. Let $f_k$ satisfy \eqref{eq:noise-scalar-lipschitz} and let $\pi:\Z^d\to\Z^d$. We define
\begin{equation}\label{eq:noise-transfer-coefficients}
    g_k(y)=f_k(y_k)e_{\pi(k)},\qquad y\in L^2(\T^d),\quad k\in\Z^d.
\end{equation}
For $\pi=\mathrm{Id}$, this is the diagonal noise \eqref{eq:noise-diagonal-coefficients}. Since $\|e_{\pi(k)}\|_{L^2}=1$, the computations of Section~\ref{sec:noise-diagonal} show that \eqref{eq:lip} holds with $L=L_0$, and $g_k(0)=0$. Note that the map $\pi$ does not need to be injective since different Brownian motions may act on the same Fourier mode. This does not affect \eqref{eq:lip}, since the sum there is taken over $k$, and each $g_k$ is driven by its own Brownian motion. When $\pi(k)\ne k$, the coefficient $g_k(y)$ may generate the mode $\pi(k)$ even if $y_{\pi(k)}=0$.

To verify \eqref{eq:weightedlip}, we take any scales satisfying \eqref{eq:scales} and compare the weight of the input frequency $k$ with that of the output frequency $\pi(k)$. Using $f_k(0)=0$, we have
\begin{align}\label{eq:noise-transfers-weighted}
    \sum_k V_j\bigl(g_k(y)\bigr)
    &=\sum_k w_j(\pi(k))|f_k(y_k)|^2\leq L_0^2\sum_k w_j(\pi(k))|y_k|^2.
\end{align}
The weights \eqref{eq:linearweights} satisfy
\begin{equation}\label{eq:noise-transfer-weight-comparison}
    w_j(\pi(k))\leq e^{a(|k|-|\pi(k)|)_+}w_j(k),
    \qquad k\in\Z^d,
\end{equation}
where $r_+=\max\{r,0\}$. Since the weights are nonincreasing, transfers toward higher frequencies give the same bound as in \eqref{eq:noise-diagonal-weighted}, for any weights satisfying \eqref{eq:weights}. Transfers toward lower frequencies introduce the additional factor in \eqref{eq:noise-transfer-weight-comparison}. The following cases show how this factor can be controlled for bounded displacements and for displacements of growing size.
\begin{itemize}
    \item \textit{Transfers toward higher frequencies.}
    If $|\pi(k)|\geq|k|$ for every $k$, the monotonicity of any weights satisfying \eqref{eq:weights} gives $w_j(\pi(k))\leq w_j(k)$. Thus \eqref{eq:noise-transfers-weighted} yields \eqref{eq:weightedlip} with $\kappa_j=L_0^2$. For instance, we may take $\pi(k)=2k$, without any restriction on the distance between the input and output frequencies.

    \item \textit{Bounded displacements toward lower frequencies.}
    Suppose that, for some $M\geq0$,
    \begin{equation}\label{eq:noise-transfer-bounded}
        |\pi(k)|\geq|k|-M,\qquad k\in\Z^d.
    \end{equation}
    With the weights \eqref{eq:linearweights}, \eqref{eq:noise-transfer-weight-comparison} gives $w_j(\pi(k))\leq e^{aM}w_j(k)$. Substituting into \eqref{eq:noise-transfers-weighted}, we obtain \eqref{eq:weightedlip} with $\kappa_j=L_0^2e^{aM}$. A fixed shift $\pi(k)=k-\ell$, $\ell\in\Z^d$, satisfies \eqref{eq:noise-transfer-bounded} with $M=|\ell|$.

    \item \textit{Growing displacements toward lower frequencies.}
    We may also allow
    \begin{equation}\label{eq:noise-transfer-logarithmic}
        |\pi(k)|\geq|k|-M-c\log(2+|k|),\qquad k\in\Z^d,
    \end{equation}
    where $M,c\geq0$ and $ac<2$. Let $K_0\geq1$ be such that $M+c\log(2+r)\leq r/2$ for $r\geq K_0$. If $4R_j\geq K_0$, then \eqref{eq:noise-transfer-logarithmic} implies $|\pi(k)|\geq|k|/2\geq2R_j$ whenever $|k|\geq4R_j$. Using \eqref{eq:noise-transfer-weight-comparison}, we obtain
    \begin{equation}\label{eq:noise-transfer-logarithmic-weights}
        \frac{w_j(\pi(k))}{w_j(k)}
        \leq
        \begin{cases}
            1,&|k|\leq R_j\ \text{or}\ |k|\geq4R_j,\\
            e^{aM}(2+4R_j)^{ac},&R_j<|k|<4R_j.
        \end{cases}
    \end{equation}
    For the finitely many $j$ with $4R_j<K_0$, we use instead the bound $w_j(\pi(k))/w_j(k)\leq e^{aR_j}$, which follows from $1\leq w_j\leq e^{aR_j}$. Hence \eqref{eq:noise-transfers-weighted} gives \eqref{eq:weightedlip} with $\kappa_j=CR_j^{ac}=o(R_j^2)$, where $C$ is independent of $j$ and chosen large enough. Note that in this case, the constants $\kappa_j$ may grow with $j$.
\end{itemize}
In the first two cases, $\kappa_j$ is independent of $j$, and in the third one, $\kappa_j=o(R_j^2)$. In all cases, \eqref{eq:smallness} holds, and Assumption~\ref{ass:spectral} is satisfied.

\subsection{Dependence on finitely many low modes}\label{sec:noise-low-modes}

This family is inspired by the dependence of noise amplitudes on finitely many coordinates considered in \cite{Mattingly2002} (see also \cite{Odasso2008} for further discussion). Fix $N\geq1$ and let $F_k$ satisfy \eqref{eq:noise-low-mode-lipschitz}. We define
\begin{equation}\label{eq:noise-low-mode-coefficients}
    g_k(y)=F_k(P_Ny),\qquad y\in L^2(\T^d),\quad k\in\Z^d.
\end{equation}
Here the dependence on the state is finite dimensional, but the noise can still be infinite dimensional: the values $F_k(P_Ny)$ may contain arbitrary Fourier modes, and infinitely many Brownian motions may be involved. Condition \eqref{eq:noise-low-mode-lipschitz} gives \eqref{eq:lip} with $L=L_0$, and $g_k(0)=F_k(0)=0$, so \eqref{eq:zero} holds. Moreover, all the coefficients vanish whenever $P_Ny=0$.

We take any scales satisfying \eqref{eq:scales} with $R_0\geq N$, and any weights satisfying \eqref{eq:weights}. The coordinates in $P_Ny$ all receive the weight $e^{aR_j}$, since $N\leq R_0\leq R_j$. Using \eqref{eq:noise-low-mode-lipschitz} and $F_k(0)=0$, we obtain
\begin{align}\label{eq:noise-low-modes-weighted}
    \sum_kV_j\bigl(g_k(y)\bigr)
    &\leq e^{aR_j}\sum_k\|F_k(P_Ny)\|_{L^2}^2\notag\\
    &\leq L_0^2e^{aR_j}\|P_Ny\|_{L^2}^2=L_0^2V_j(P_Ny)\leq L_0^2V_j(y).
\end{align}
Consequently, \eqref{eq:weightedlip} holds with $\kappa_j=L_0^2$, independently of the choice of the weights on $(R_j,2R_j)$. Since $\kappa_j$ is independent of $j$, condition \eqref{eq:smallness} holds, and Assumption~\ref{ass:spectral} is satisfied.

For instance, fix $\ell\in\Z^d$ with $|\ell|\leq N$ and consider
\begin{equation}\label{eq:noise-low-mode-example}
    g_k(y)=\mu_k\sin(y_\ell)e_k,\qquad k\in\Z^d,
    \qquad \sum_k\mu_k^2<\infty,
\end{equation}
where the amplitudes $\mu_k$ are real. Since the sine function is Lipschitz with constant 1, \eqref{eq:noise-low-mode-lipschitz} holds with $L_0^2=\sum_k\mu_k^2$, and \eqref{eq:noise-low-modes-weighted} gives $\kappa_j=\sum_k\mu_k^2$. If infinitely many $\mu_k$ are nonzero, a single low Fourier coordinate determines the noise amplitudes in infinitely many output modes.

Note that this family does not cover nonlinearities evaluated pointwise on the full state. We examine this case in more detail in Section~\ref{sec:limitations}.

\subsection{Interactions within frequency blocks}\label{sec:noise-blocks}

The last family allows for nonlinear interactions among a growing number of Fourier coordinates at arbitrarily high frequencies. The interacting frequencies may be separated by distances comparable with their size, without requiring the noise amplitudes to decay. This differs from the families in Sections~\ref{sec:noise-transfers} and~\ref{sec:noise-low-modes} in the following respects:
\begin{itemize}
    \item In Section~\ref{sec:noise-transfers}, each amplitude depends on a single Fourier coordinate.
    \item In Section~\ref{sec:noise-low-modes}, the dependence on the state may be general and nonlinear, but all input modes belong to one fixed space $E_N$.
\end{itemize}

Let $\delta_q$ be the projections in \eqref{eq:noise-frequency-blocks}, with an integer $B\geq2$, and let $F_q$ satisfy \eqref{eq:noise-block-lipschitz}. We define
\begin{equation}\label{eq:noise-block-coefficients}
    g_q(y)=F_q(\delta_qy),\qquad y\in L^2(\T^d),\quad q\geq-1.
\end{equation}
Here the Brownian motions are indexed by $q\geq-1$ instead of $k\in\Z^d$. Since both index sets are countable, this is only a relabeling of the family $(\beta_k)_{k\in\Z^d}$ in \eqref{eq:system}, and all the results above apply without change. Each coefficient may depend on all the coordinates in its block and generate other modes in the same block. A nonlinear example is
\begin{equation}\label{eq:noise-block-sine}
    F_q(u)=\delta_q(\sin u),\qquad u\in\operatorname{Ran}\delta_q,
\end{equation}
where the sine is evaluated pointwise. Since $\delta_q$ is an orthogonal projection and the sine is Lipschitz with constant $1$, \eqref{eq:noise-block-lipschitz} holds with $L_0=1$.

For the general coefficients \eqref{eq:noise-block-coefficients}, orthogonality and \eqref{eq:noise-block-lipschitz} give, with $v=y-z$,
\begin{equation*}
    \sum_{q\geq-1}\|g_q(y)-g_q(z)\|_{L^2}^2
    \leq L_0^2\sum_{q\geq-1}\|\delta_qv\|_{L^2}^2
    =L_0^2\|v\|_{L^2}^2.
\end{equation*}
Thus \eqref{eq:lip} holds with $L=L_0$, and $g_q(0)=0$, so \eqref{eq:zero} holds.

To verify the weighted estimate, we choose
\begin{equation}\label{eq:noise-block-weights}
    R_j=B^j,\qquad
    w_j(r)=
    \begin{cases}
        e^{aR_j},&0\leq r\leq R_j,\\
        1,&r>R_j.
    \end{cases}
\end{equation}
The relation $R_{j+1}=BR_j$, with $B\geq2$, gives \eqref{eq:scales}, and the weights satisfy \eqref{eq:weights}, since \eqref{eq:weights} allows a jump at $R_j$. By \eqref{eq:noise-frequency-blocks}, the blocks with $-1\leq q<j$ contain exactly the frequencies $|k|\leq R_j$, while those with $q\geq j$ contain $|k|>R_j$. Thus definition \eqref{eq:lyap} becomes
\begin{align}\label{eq:noise-block-energy}
    V_j(v)
    &=e^{aR_j}\sum_{|k|\leq R_j}|v_k|^2
       +\sum_{|k|>R_j}|v_k|^2=e^{aR_j}\sum_{q=-1}^{j-1}\|\delta_qv\|_{L^2}^2
       +\sum_{q\geq j}\|\delta_qv\|_{L^2}^2.
\end{align}
The coefficient $g_q(y)$ belongs to $\operatorname{Ran}\delta_q$, so we can separate its contribution over the same bands. Using \eqref{eq:noise-block-lipschitz}, $F_q(0)=0$ and \eqref{eq:noise-block-energy}, we obtain
\begin{align}\label{eq:noise-blocks-weighted}
    \sum_{q\geq-1}V_j\bigl(g_q(y)\bigr)
    &=e^{aR_j}\sum_{q=-1}^{j-1}\|g_q(y)\|_{L^2}^2+\sum_{q\geq j}\|g_q(y)\|_{L^2}^2\notag\\
    &\leq L_0^2\left(
       e^{aR_j}\sum_{q=-1}^{j-1}\|\delta_qy\|_{L^2}^2
       +\sum_{q\geq j}\|\delta_qy\|_{L^2}^2
       \right)=L_0^2V_j(y).
\end{align}
Consequently, \eqref{eq:weightedlip} holds with $\kappa_j=L_0^2$. Since $\kappa_j$ is independent of $j$, condition \eqref{eq:smallness} holds, and Assumption~\ref{ass:spectral} is satisfied.

For instance, on $\T$, consider the linear coefficients
\begin{equation}\label{eq:noise-block-large-transfer}
    g_q(y)=y_{-B^{q+1}}e_{-(B^q+1)},\qquad q\geq0,
    \qquad g_{-1}=0.
\end{equation}
They are of the form \eqref{eq:noise-block-coefficients} with $F_q(u)=u_{-B^{q+1}}e_{-(B^q+1)}$, which is linear with Lipschitz constant $1$. Since $B^q<B^q+1\leq2B^q\leq B^{q+1}$, both the input frequency $B^{q+1}$ and the output frequency $B^q+1$ belong to the block $q$, so $F_q$ maps $\operatorname{Ran}\delta_q$ into itself. The two frequencies are separated by $(B-1)B^q-1$, while the Lipschitz constant is $1$ for every $q$. Hence \eqref{eq:noise-blocks-weighted} gives $\kappa_j=1$. With the weights \eqref{eq:linearweights} and the same sequence $R_j=B^j$, however, the choice $v=e_{-B^{j+1}}$, with $j\geq1$, gives $g_q(v)=0$ for $q\ne j$ and
\begin{equation}\label{eq:noise-block-gradual-loss}
    V_j(v)=1,\qquad V_j(g_j(v))=e^{a(R_j-1)},
\end{equation}
since the frequency $R_j+1$ of $g_j(v)$ lies in $(R_j,2R_j)$. Thus \eqref{eq:weightedlip} would require $\kappa_j\geq e^{a(R_j-1)}$, which contradicts \eqref{eq:smallness}. This illustrates that the profile in \eqref{eq:linearweights} is not a universal choice.

\section{Pointwise nonlinearities and our assumption}\label{sec:limitations}

The examples in Section~\ref{sec:noise-examples} allow several forms of nonlinear dependence on the state. In Section~\ref{sec:noise-diagonal}, a scalar function is applied to each Fourier coordinate. In Section~\ref{sec:noise-low-modes}, a nonlinear function may be evaluated pointwise on a finite Fourier projection of the state. In Section~\ref{sec:noise-blocks}, the nonlinearity may involve all the coordinates in a frequency block and it may even be evaluated pointwise, as in \eqref{eq:noise-block-sine}, provided that its output is projected onto the same block. These examples lead us to ask whether a nonlinear function applied directly to the full state satisfies \Cref{ass:spectral}.

More precisely, let $f:\R\to\R$ be globally Lipschitz with constant $L_f$, and assume that $f(0)=0$. We consider the equation
\begin{equation}\label{eq:pointwise-system-v3}
    dy-\Delta y\,dt=\ind h\,dt+f(y)\,d\beta(t),
    \qquad y(0)=y_0,
\end{equation}
where $\beta$ is a one-dimensional standard Brownian motion and $f(y)$ is evaluated pointwise. The assumptions on $f$ ensure \eqref{eq:lip}--\eqref{eq:zero}, so the well-posedness result of Section~\ref{sec:prelim} applies.

We would like to understand whether a single localized control in the drift suffices for \eqref{eq:pointwise-system-v3}\footnote{Null controllability for semilinear stochastic parabolic equations in the two-control setting recalled in \eqref{eq:intro-two-controls} was established in \cite[Theorem~1.1]{HSLBP2023}. That result allows globally Lipschitz nonlinearities in both the drift and the diffusion. The additional control acts throughout the domain and can compensate for the nonlinear diffusion term.}. To study this question using \Cref{thm:main}, we examine whether the coefficient $f(y)$ satisfies \Cref{ass:spectral}, that is, whether we can choose scales satisfying \eqref{eq:scales} and weights satisfying \eqref{eq:weights} such that
\begin{equation}\label{eq:pointwise-weighted-condition-v3}
    V_j(f(y))\leq\kappa_j V_j(y),
    \qquad y\in L^2(\T^d),
    \qquad \frac{\kappa_j}{R_j^2}\longrightarrow0.
\end{equation}
Since \Cref{thm:main} only gives a sufficient condition, a negative answer does not imply that \eqref{eq:pointwise-system-v3} fails to be null controllable. We begin with an example that explains the difficulty.

\subsection{Generation of the constant mode}

For the remainder of this section, we take $d=1$ and write $\T=\R/\Z$. Similar considerations apply in higher dimensions.

Consider $f(r)=1-\cos r$. This function is smooth, globally Lipschitz with constant $1$, and vanishes at zero. Fix $0<\varepsilon\leq1$ and, for an integer $N\geq1$, take
\begin{equation}\label{eq:pointwise-cosine-input-v3}
    y_N(x)=\varepsilon\cos(2\pi Nx),\qquad x\in\T.
\end{equation}
We have $\|y_N\|_{L^2}^2=\varepsilon^2/2$. By Taylor's formula we have that $f(r)=r^2/2+\rho(r)$, with $|\rho(r)|\leq |r|^4/24$, so
\begin{equation}\label{eq:pointwise-cosine-expansion-v3}
    f(y_N(x))
    =\frac{\varepsilon^2}{4}
       \bigl(1+\cos(4\pi Nx)\bigr)
       +r_{\varepsilon,N}(x),
\end{equation}
where $r_{\varepsilon,N}(x)=\rho(y_N(x))$ and $\|r_{\varepsilon,N}\|_{L^\infty}\leq\varepsilon^4/24$. Thus the constant Fourier coefficient satisfies
\begin{equation}\label{eq:pointwise-cosine-mean-v3}
    (f(y_N))_0=\int_{\T}f(y_N)\,dx
    \geq\frac{\varepsilon^2}{4}-\frac{\varepsilon^4}{24}
    \geq\frac{\varepsilon^2}{8},
\end{equation}
independently of the input frequency $N$.

For an integer $N_j>2R_j$, the input receives weight one, so $V_j(y_{N_j})=\varepsilon^2/2$, while the constant mode receives weight $e^{aR_j}$, giving $V_j(f(y_{N_j}))\geq e^{aR_j}|(f(y_{N_j}))_0|^2$. Taking $y=y_{N_j}$ in \eqref{eq:pointwise-weighted-condition-v3} therefore gives
\begin{equation}\label{eq:pointwise-cosine-kappa-v3}
    \kappa_j\geq\frac{V_j(f(y_{N_j}))}{V_j(y_{N_j})}
    \geq\frac{\varepsilon^2}{32}e^{aR_j},
\end{equation}
which contradicts \eqref{eq:smallness}. The obstruction therefore occurs even for smooth states of arbitrarily small amplitude.

At this point, let us compare this example with the spatial multiplier $y\mapsto\cos(2\pi x)y$ in Section~\ref{sec:main-ideas}, where multiplication shifts each frequency by one, and gradually decreasing weights give a bound independent of the scale. Here, the transfer is from a frequency above $2R_j$ directly to the constant mode, so changing the intermediate weights cannot remove the exponential loss.

In this example, $y_N(x)=u(Nx)$ with $u(t)=\varepsilon\cos(2\pi t)$. The profile $u$ has zero mean, while $f(u)$ has nonzero mean. The next lemma repeats this construction for an arbitrary mean-zero profile and relates the weighted estimate to the mean of its image under $f$.

We set
\begin{equation*}
    L^2_0(\T)=\Big\{u\in L^2(\T):\int_\T u(t)\,dt=0\Big\}.
\end{equation*}
For an integer $N\geq1$ and $u\in L^2(\T)$, we write
\begin{equation}\label{eq:pointwise-oscillating-state-v3}
    (S_Nu)(x)=u(Nx),\qquad x\in\T.
\end{equation}

We have the following result.

\begin{lemma}\label{lem:pointwise-mean-v3}
Let $f$ be as above. Fix $j\geq0$, a scale $R_j\geq1$ and a weight $w_j$ satisfying \eqref{eq:weights}. Assume that $\kappa_j\geq0$ satisfies
\begin{equation}\label{eq:pointwise-one-sided-v3}
    V_j(f(y))\leq\kappa_jV_j(y),\qquad y\in L^2(\T).
\end{equation}
Then
\begin{equation}\label{eq:pointwise-mean-bound-v3}
    e^{aR_j}\Big|\int_\T f(u(t))\,dt\Big|^2\leq\kappa_j\|u\|_{L^2(\T)}^2,
    \qquad u\in L^2_0(\T).
\end{equation}
\end{lemma}

\begin{proof}
Let $u\in L^2_0(\T)$ and fix an integer $N>2R_j$. Using the basis \eqref{eq:fourierbasis} with $d=1$, we have
\begin{equation*}
    u=\sum_{n\in\Z\setminus\{0\}}u_ne_n,
    \qquad
    S_Nu=\sum_{n\in\Z\setminus\{0\}}u_ne_{Nn},
\end{equation*}
with both series converging in $L^2(\T)$. Every Fourier mode of $S_Nu$ thus has modulus at least $N>2R_j$, where $w_j=1$. Since $S_N$ preserves the $L^2$ norm, we obtain
\begin{equation*}
    V_j(S_Nu)=\|S_Nu\|_{L^2}^2=\|u\|_{L^2(\T)}^2.
\end{equation*}
On the other hand, the change of variables $t=Nx$ and periodicity give
\begin{equation*}
    (f(S_Nu))_0=\int_{\T}f(u(Nx))\,dx=\int_\T f(u(t))\,dt.
\end{equation*}
Since $w_j(0)=e^{aR_j}$, we have
\begin{equation*}
    e^{aR_j}\Big|\int_\T f(u(t))\,dt\Big|^2
    \leq V_j(f(S_Nu))
    \leq\kappa_jV_j(S_Nu)
    =\kappa_j\|u\|_{L^2(\T)}^2,
\end{equation*}
which proves \eqref{eq:pointwise-mean-bound-v3}.
\end{proof}

\subsection{General pointwise nonlinearities}

We now take a closer look at which functions $f$ preserve the mean-zero property for every periodic profile.

Assuming \eqref{eq:pointwise-weighted-condition-v3}, we have $\kappa_je^{-aR_j}\to0$ by \eqref{eq:smallness} and since $R_j\to\infty$. Hence, Lemma~\ref{lem:pointwise-mean-v3} implies that $\int_\T f(u)\,dt=0$ for every $u\in L^2_0(\T)$. The next lemma shows that considering only functions taking two values already forces $f$ to be linear.

\begin{lemma}\label{lem:pointwise-linear-v3}
Let $f:\R\to\R$ satisfy $f(0)=0$. Assume that $\int_\T f(u(t))\,dt=0$ for every $u\in L^2_0(\T)$ taking at most two values. Then $f(r)=f(1)r$ for every $r\in\R$.
\end{lemma}

\begin{proof}
Let $r>0$ and $\lambda>0$, and set $\theta=\lambda/(1+\lambda)$. Consider the periodic profile
\begin{equation}\label{eq:pointwise-two-value-profile-v3}
    u(t)=\begin{cases}
        r,&0\leq t<\theta,\\
        -\lambda r,&\theta\leq t<1.
    \end{cases}
\end{equation}
Since $(1-\theta)\lambda=\theta$, this profile has zero mean. The assumption gives
\begin{equation*}
    0=\int_\T f(u(t))\,dt
    =\frac{\lambda f(r)+f(-\lambda r)}{1+\lambda},
\end{equation*}
and therefore $f(-\lambda r)=-\lambda f(r)$ for all $r>0$ and $\lambda>0$. Taking $\lambda=1$ gives $f(-r)=-f(r)$ for $r>0$, while taking $r=1$ gives $f(s)=f(1)s$ for $s<0$. Together with $f(0)=0$, these identities give $f(r)=f(1)r$ for every $r\in\R$.
\end{proof}

By \Cref{lem:pointwise-linear-v3}, every nonlinear $f$ admits a mean-zero profile whose image has nonzero mean. Applying \Cref{lem:pointwise-mean-v3} to this profile gives an exponential lower bound for $\kappa_j$, independently of the intermediate weights. The following proposition quantifies this bound in terms of $f$.

\begin{proposition}\label{prop:pointwise-rigidity-v3}
Let $f:\R\to\R$ be globally Lipschitz with constant $L_f$, and assume that $f(0)=0$.
\begin{itemize}
    \item[(i)] If $f(r)=cr$ for some $c\in\R$, then
    \begin{equation}\label{iden_lin}
        V_j(f(y))=c^2V_j(y),\qquad y\in L^2(\T),
    \end{equation}
    for every choice of weights satisfying \eqref{eq:weights}.
    \item[(ii)] If $f$ is not linear, the constant
    \begin{equation}\label{eq:pointwise-cf-v3}
        c_f=\sup\Big\{\frac{\big|\int_\T f(u(t))\,dt\big|^2}{\|u\|_{L^2(\T)}^2}:\ u\in L^2_0(\T)\setminus\{0\}\Big\}
    \end{equation}
    satisfies $0<c_f\leq L_f^2$. For every $j\geq0$, every scale $R_j\geq1$ and every weight $w_j$ satisfying \eqref{eq:weights}, any constant $\kappa_j$ satisfying \eqref{eq:pointwise-one-sided-v3} must satisfy
    \begin{equation}\label{eq:pointwise-kappa-lower-v3}
        \kappa_j\geq c_fe^{aR_j}.
    \end{equation}
\end{itemize}
In particular, the coefficient $f(y)$ in \eqref{eq:pointwise-system-v3} satisfies \Cref{ass:spectral} if and only if $f$ is linear.
\end{proposition}

\begin{proof}
Identity \eqref{iden_lin} follows directly. Thus \Cref{ass:spectral} holds with $\kappa_j=c^2$ and any scales satisfying \eqref{eq:scales}.

Assume now that $f$ is not linear. Since $|f(r)|\leq L_f|r|$, we have
\begin{equation*}
    \Big|\int_\T f(u(t))\,dt\Big|
    \leq L_f\|u\|_{L^1(\T)}
    \leq L_f\|u\|_{L^2(\T)},
\end{equation*}
so $c_f\leq L_f^2$. By \Cref{lem:pointwise-linear-v3}, there exists a nonzero $u\in L^2_0(\T)$ such that $\int_\T f(u)\,dt\neq0$, and hence $c_f>0$.

Dividing \eqref{eq:pointwise-mean-bound-v3} by $\|u\|_{L^2(\T)}^2$ and taking the supremum over $u\in L^2_0(\T)\setminus\{0\}$ proves \eqref{eq:pointwise-kappa-lower-v3}. The exponential lower bound \eqref{eq:pointwise-kappa-lower-v3} is incompatible with \eqref{eq:smallness}, which completes the proof.
\end{proof}

For the simple choice $f(r)=\sin r$, we can take $r=\pi/2$ and $\lambda=1/3$ in \eqref{eq:pointwise-two-value-profile-v3}. Then $\theta=1/4$, $\int_\T f(u)\,dt=-1/8$ and $\|u\|_{L^2(\T)}^2=\pi^2/12$, so $c_f\geq3/(16\pi^2)$, and \eqref{eq:pointwise-kappa-lower-v3} yields $\kappa_j\geq3e^{aR_j}/(16\pi^2)$.

Note, however, that we can still evaluate nonlinear functions pointwise in several interesting cases. For instance, for fixed $N$, the coefficient
\begin{equation*}
    y\longmapsto f(P_Ny)
\end{equation*}
belongs to the family in Section~\ref{sec:noise-low-modes}, even though its output may contain arbitrarily high frequencies. If $R_0\geq N$, all input modes receive the maximal weight $e^{aR_j}$, and no output mode has a larger weight. Thus \eqref{eq:noise-low-modes-weighted} gives the required estimate, with $\kappa_j=L_f^2$. The obstruction in Proposition~\ref{prop:pointwise-rigidity-v3} arises when arbitrarily high input frequencies can generate the constant mode, as in \Cref{lem:pointwise-mean-v3}.

The question remains whether, for a general globally Lipschitz nonlinearity $f$ applied directly to the full state, equation \eqref{eq:pointwise-system-v3} is null controllable in any positive time by means of a single localized control in the drift.

\bibliographystyle{alpha}
\bibliography{bib_stab}

\bigskip

\begin{flushleft}
\textbf{Víctor Hernández-Santamaría} and \textbf{Liliana Peralta}\\
Departamento de Matem\'aticas, Facultad de Ciencias\\
Universidad Nacional Autónoma de México \\
Circuito Exterior, C.U.\\
04510, Coyoacán, CDMX, Mexico\\
\texttt{victor.santamaria@ciencias.unam.mx \\ lylyaanaa@ciencias.unam.mx}
\end{flushleft}

\end{document}